\documentclass[reqno, 11pt]{amsart}
\usepackage[utf8]{inputenc}
\usepackage[all]{xy}
\usepackage{enumitem}
\usepackage[english]{babel}
\usepackage[dvipsnames]{xcolor}
\usepackage{graphicx}
\usepackage[colorlinks=true, linkcolor=MidnightBlue, citecolor=ForestGreen, urlcolor=green]{hyperref}
\usepackage{setspace}
\usepackage{cancel}
\usepackage[left=2.5cm, right=2.5cm, bottom=2cm]{geometry} 
\usepackage{amsmath, amssymb, amsthm, mathtools}
\usepackage{latexsym}
\usepackage{url}
\usepackage{bbm}
\usepackage[capitalise,nameinlink]{cleveref}
\crefname{assum}{Assumption}{Assumptions}

\AddToHook{env/theorem/begin}{\crefalias{theorem}{theorem}}
\AddToHook{env/lemma/begin}{\crefalias{theorem}{lemma}}
\AddToHook{env/proposition/begin}{\crefalias{theorem}{proposition}}
\AddToHook{env/corollary/begin}{\crefalias{theorem}{corollary}}
\AddToHook{env/definition/begin}{\crefalias{theorem}{definition}}
\AddToHook{env/example/begin}{\crefalias{theorem}{example}}
\AddToHook{env/remark/begin}{\crefalias{theorem}{remark}}

\newtheorem{theorem}{Theorem}[section]
\newtheorem{lemma}[theorem]{Lemma}
\newtheorem{proposition}[theorem]{Proposition}
\newtheorem{corollary}[theorem]{Corollary}
\theoremstyle{definition}
\newtheorem{definition}[theorem]{Definition}

\theoremstyle{remark}
\newtheorem{remark}[theorem]{Remark}
\newtheorem{assum}{Assumption}

\newcommand{\per}{\mathrm{per}}

\newcommand{\Ai}{\mathrm{Ai}}

\newcommand{\ld}{\lambda}

\newcommand{\al}{\alpha}
\newcommand{\veps}{\varepsilon}
\newcommand{\vp}{\varphi}

\newcommand{\vt}{\vartheta}

\newcommand{\kI}{\mathfrak{I}}
\newcommand{\kB}{\mathfrak{B}}

\newcommand{\U}{\mc{U}}

\DeclareMathOperator{\supp}{\mathrm{supp}}
\providecommand{\norm}[1]{\lVert#1\rVert}

\providecommand{\inn}[1]{\langle#1\rangle}

\newcommand{\mc}{\mathcal}
\newcommand{\A}{\mc{A}}

\newcommand{\D}{\mathcal{D}}
\newcommand{\E}{\mc{E}}
\newcommand{\F}{\mc{F}}
\newcommand{\G}{\mc{G}}
\renewcommand{\L}{\mc{L}}

\renewcommand{\O}{\mathcal{O}}

\newcommand{\V}{\mathcal{V}}
\newcommand{\X}{\mc{X}}

\newcommand{\R}{\mathbb{R}}
\newcommand{\N}{\mathbb{N}}

\newcommand{\kC}{\mathfrak{C}}
\newcommand{\aux}{\mathrm{aux}}
\newcommand{\bx}{\mathbf{x}}
\newcommand{\bt}{\mathbf{t}}
\newcommand{\bu}{\mathbf{u}}
\newcommand{\bL}{\mathbf{L}}

\begin{document}

\title[Optimal time and cost of uniform null controllability for a linear KdV equation]{Optimal time and cost of uniform null controllability\\ for a linear Korteweg-de Vries equation\\ with a Neumann control}
\author[]{Cristóbal Loyola}
\date{\today}
% 35B25 Singular perturbations in context of PDEs
% 35Q53 KdV equations (Korteweg-de Vries equations)
% 93B05 Controllability 
% 93C20 Control/observation systems governed by partial differential equations
\address{Université Marie et Louis Pasteur, CNRS, Institut UTINAM, Équipe de physique théorique, F-25000 Besançon, France.}
\email{caloyola@univ-fcomte.fr}

\allowdisplaybreaks
\numberwithin{equation}{section}

\begin{abstract}
    In this article we study a linear Korteweg-de Vries equation with a Neumann control at $x=L$, a small dispersion parameter $\veps$ and transport coefficient $M$. By exploiting the structure of the controllability Gramian and an exponential dissipation estimate, we prove that as $\veps\to 0^+$ the time of uniform null controllability is $T_{\mathrm{unif}}=L/M$, corresponding to that of the underlying transport equation. Above this threshold, we provide an upper bound on the cost that yields exponential decay and we identify the optimal convergence rate. Below this threshold, we provide a lower bound that yields exponential blow-up by a recent transfer argument due to H.-M. Nguyen for the study of the cost of fast controls.
\end{abstract}

\maketitle
\setcounter{tocdepth}{1}
\tableofcontents

\section{Introduction}

Let $T>0$, $L>0$ and set $Q_T:=(0,T)\times (0,L)$. In this article we study the uniform null controllability in the vanishing dispersion limit of the following linear Korteweg-de Vries equation
\begin{align}\label{eq:main-KdV}
\left\{
\begin{array}{rl}
y_t+\veps y_{xxx}-My_x = 0, & (t,x)\in Q_T,\\
y(t, 0)=y(t, L)=0, & t\in (0, T),\\
y_{x}(t, L) = u(t), & t\in (0, T),\\
y(0, x) =  y_0(x), & x\in (0, L),
\end{array}
\right.
\end{align}
where $\veps>0$, $M>0$ are the dispersion and transport coefficients, respectively, $u$ is the control and $y_0$ is the initial condition. The Korteweg-de Vries equation (KdV) is a well-known dispersive equation, introduced by Korteweg and de Vries \cite{KdV1895} to model the propagation of water waves in a shallow channel, namely, water waves with small amplitude and large wavelength compared to the undisturbed depth profile. In our model, $\veps$ is proportional to the undisturbed depth profile and so it is meaningful to consider it as a small parameter. That said, the aim of this article is to understand the behavior of the cost of null controllability of this model as $\veps\to 0^+$.

Controllability properties of the KdV equation start with the pioneering work of Russell and Zhang \cite{RZ93, RZ96}. Notably, Rosier \cite{Ros97} obtained the first results on exact boundary controllability with a Neumann control, showing the importance of the transport term in \eqref{eq:main-KdV}: in the case $M=-1$ there is a countable set of critical lengths for which the linear system is not controllable. Since then, a huge body of literature has been dedicated to the topic; we refer to Cerpa \cite{Cer14} for a survey of results up to 2014, and to Niu and Xiang \cite{NX25} and the references therein for a more recent account on them.
With the parameters fixed, it is known that \eqref{eq:main-KdV} is null controllable: for every $\veps>0$, $T>0$ and $y_0\in L^2(0, L)$ we can find a control $u^\veps\in L^2(0, T)$ steering the solution $y=y^\veps$ of \eqref{eq:main-KdV} to $0$ at $t=T$, that is, $y^\veps(T, \cdot)=0$. The quantity which measures the cost of the null controllability of \eqref{eq:main-KdV} with respect to the parameters $(\veps, T)$ is defined as
\begin{align}\label{eq:def:cost}
    \kC_{\mathrm{cost}}(\veps, T)=\sup_{\substack{y_0\in L^2(0, L)\\ y_0\neq 0}}\inf_{\substack{u^\veps\in L^2(0, T)\\ y^\veps(T,\cdot)=0}} \dfrac{\norm{u^\veps}_{L^2(0, T)}}{\norm{y_0}_{L^2(0, L)}},
\end{align}
that is, it is the best constant such that for given $\veps>0$ and $T>0$, for any $y_0\in L^2(0, L)$ it holds
\begin{align*}
    \norm{u^\veps}_{L^2(0, T)}\leq \kC_{\mathrm{cost}}(\veps, T)\norm{y_0}_{L^2(0, L)},
\end{align*}
among null controls $u^\veps\in L^2(0, T)$ of \eqref{eq:main-KdV}.
The constant $\kC_{\mathrm{cost}}(\veps, T)$ is well defined provided that the equation \eqref{eq:main-KdV} is well posed and null controllable, meaning that $\kC_{\mathrm{cost}}(\veps, T)\in [0, +\infty)$, and we use the convention that $\kC_{\mathrm{cost}}(\veps, T)=+\infty$ otherwise.
Formally, as $\veps\to 0$ the solutions of \eqref{eq:main-KdV} converge to the trajectories of the transport equation $y_t-My_x=0$ with $y(t, L)=0$. When controlled on the right, by following the characteristics, the transport equation is null controllable with control equal to zero as long as $T\geq L/M$, and not null controllable for $T<L/M$. This heuristic suggests that as $\veps\to 0^+$, there is a minimal time of null controllability $T_{\mathrm{unif}}$ and the behaviour of $\kC_{\mathrm{cost}}(\veps, \cdot)$ depends on this threshold: for $T>T_{\mathrm{unif}}$ we expect it to go to zero, and to blow-up otherwise.

Concerning the control properties of the linear KdV in the vanishing dispersion limit, the first uniform results have been obtained by Glass and Guerrero \cite{GG08:exact-uniform-null-KdV}. Their result provides a bounded control cost as $\veps\to 0^+$, with the aid of three controls and for large enough time $T\gtrsim L/M$, by combining estimates on the Airy kernel along with energy and Carleman estimates. In a second work by the same authors \cite{GG09:diff-disp-KdV}, exponential decay and blow-up for the cost is established in the vanishing diffusion-dispersion limit in the regimes $T\gtrsim L/M$ and $T<L/M$, respectively, with the aid of a single Dirichlet control at $x=0$. There, the key new ingredient is an exponential dissipation estimate, which emulates the decay given by the Airy kernel on the whole line.
In neither of these works the time threshold is quantified. Following their method and by tracking the Carleman estimates constants, Carreño and the author \cite{CL23} obtained explicit bounds on the time for uniform null controllability in two cases, frst with one active control at $x=0$, and second with two active controls at $x=L$, obtaining $T\geq 24.31 L/M$ and $T\geq 23.25 L/M$, respectively. Although explicit, the method did not lead to any conjecture on what the optimal threshold should be.

Our first main result confirms the transport equation heuristics with an explicit upper bound on the cost and optimal convergence rate.

\begin{theorem}\label{thm:mainupper}
    Let $M>0$ and $L>0$. If $T>L/M$, then there exists a constant $C=C(T, M, L)>0$ such that for every $\veps\in (0, 1]$, the null control cost defined in \eqref{eq:def:cost} satisfies
    \begin{align}\label{ineq:cost-upper}
        \kC_{\mathrm{cost}}(\veps, T)\leq \dfrac{C}{\sqrt{\veps}}\exp\left(-\dfrac{2}{3\sqrt{3}}\dfrac{(MT-L)^{3/2}}{(\veps T)^{1/2}}\right).
    \end{align}
    Moreover, this exponential decay rate is sharp
    \begin{align}\label{eq:cost-sharp-rate}
        \lim_{\veps\to 0^+} \sqrt{\veps}\ln \kC_{\mathrm{cost}}(\veps, T)=-\dfrac{2}{3\sqrt{3}}\dfrac{(MT-L)^{3/2}}{T^{1/2}}.
    \end{align}
\end{theorem}

The proof of the upper bound \eqref{ineq:cost-upper} relies on a characterization of the null controllability for \eqref{eq:main-KdV} through its controllability Gramian and an exponential dissipation estimate \cite{GG09:diff-disp-KdV}. Furthermore, the latter combined with suitable estimates coming from the Airy function kernel for well-localized solutions of the linear KdV on the line lead us to the sharp decay rate \eqref{eq:cost-sharp-rate}.

Our second main result provides an explosion rate below the transport equation threshold.
\begin{theorem}\label{thm:mainlower}
        Let $M>0$ and $L>0$. If $T<L/M$, then there exist $c>0$ and $\veps_0>0$, both depending on $T, L$ and $M$, such that for any $\veps\in (0, \veps_0)$ it holds
    \begin{align}\label{ineq:cost-lower}
        \kC_{\mathrm{cost}}(\veps, T)\geq  c\veps\exp\left(\dfrac{2}{3\pi\sqrt{3}}\dfrac{(L-MT)^{3/2}}{(\veps T)^{1/2}}\right).
    \end{align}
\end{theorem}

The proof of the lower bound \eqref{ineq:cost-lower} hinges on a transfer method due to Nguyen \cite{Ngu26:KdV} in the context of explicit bounds for the cost of fast controls. The main idea is to link the uniform control cost of \eqref{eq:main-KdV} with that of an auxiliary system with good spectral properties, so the moment method applies and lower bounds on the latter imply lower bounds on the former. Observe that the explosion rate of \eqref{ineq:cost-lower} mirrors the sharp convergence rate in \eqref{eq:cost-sharp-rate}, up to a factor of $\tfrac{1}{\pi}$. We believe this factor is an artifact of the proof, and thus we do not expect this rate to be the optimal one.

In view of the transport equation heuristic, we introduce
\begin{align*}
    T_{\mathrm{unif}}:=\inf\Big\{ T>0\ \big|\ \limsup_{\veps\to 0^+}\kC_{\mathrm{cost}}(\veps, T)<+\infty\Big\},
\end{align*}
which stands for the minimal time for which the cost remains bounded as $\veps\to 0^+$. In this direction, our previous results clearly identify this threshold and yield the following corollary.

\begin{corollary}\label{cor:Tunif}
    Let $M>0$ and $L>0$.
    \begin{enumerate}
        \item If $T>L/M$, then $\kC_{\mathrm{cost}}(\veps, T)\to 0$ exponentially as $\veps\to 0^+$.
        \item If $T<L/M$, then $\kC_{\mathrm{cost}}(\veps, T)\to +\infty$ exponentially as $\veps\to 0^+$.
    \end{enumerate}
    Consequently, $T_{\mathrm{unif}}=L/M$.
\end{corollary}

The best we could say with our method at the threshold $T=T_{\mathrm{unif}}$, is that the cost does not blow up nor decay exponentially, and that it can be bounded as
\begin{align*}
    \kC_{\mathrm{cost}}(\veps, T_{\mathrm{unif}})\leq \dfrac{L\sqrt{M}}{2\pi^{3/2}}\veps^{-1},
\end{align*}
for every $\veps>0$, see \cref{rk:critical} below. Our results do not provide an answer in this case, so it remains open. We point out that the technique we employ here is quite particular to the structure provided by the Neumann boundary control and it does not seem to be well suited to other control configurations such as the case of one Dirichlet boundary control at $x=0$, see \cref{ss:dirichlet} below.

It is worth mentioning that uniform null controllability seems to be quite sensitive to the boundary conditions, the number of controls and where they are located. For instance, other configurations have been explored by Carreño and Guerrero, where Colin-Ghidaglia boundary conditions $y(\cdot, 0), y_x(\cdot, L)$ and $y_{xx}(\cdot, L)$ are considered. In \cite{CG15} it is proven that, with only one Dirichlet control at $x=0$, for $M>0$ the cost blow-up exponentially for every $T>0$, while for $M<0$ it blow-up for $T<L/|M|$. In \cite{CG18}, with the aid of two controls, one on the trace $y_{xx}(\cdot, L)$ and another one on one of the remaining traces, and a further restriction on the initial data, it is shown that the cost decays exponentially for $T\gtrsim L/M$.

\subsection{Brief literature} Concerning the problem of uniform null controllability in the context of one-dimensional transport-diffusion equations with constant $M$, we mention the pioneering work of Coron and Guerrero \cite{CG05}, where upper and lower bounds for $T_{\mathrm{unif}}$, depending on the sign of $M$, were established by combining a dissipation estimate with suitable Carleman estimates. Their bounds were not sharp and were successively improved in different works; see Glass \cite{Gla10:heat-unif-complex} by complex analysis tools and Lissy \cite{Lis15} by a spectral analysis approach. Lissy \cite{Lis14:link} established a link between the uniform null controllability and the cost of fast controls for the heat equation. Recently Lissy \cite{Lis26} proved the sharpness of the upper bound on the cost of fast controls due to Dardé and Ervedoza \cite{DE19}, thus showing that the upper bounds on $T_{\mathrm{unif}}$ obtained through this transfer method cannot be improved, but still leaving a gap. This gap has been recently closed by Koike and Laheurte \cite{KL26}, where the sharp $T_{\mathrm{unif}}$ is obtained in both cases: $T_{\mathrm{unif}}=2L/M$ if $M>0$ and $T_{\mathrm{unif}}=(2+2\sqrt{2})L/|M|$ if $M<0$, disproving the initial conjecture by Coron-Guerrero.

When it comes to variable transport, Laurent and Léautaud \cite{LL23:1d-transport} studied this problem in one dimension, providing upper and lower bounds on the minimal time of uniform controllability. Concerning the multidimensional case, for time-space dependent general fields, we first mention the work of Guerrero and Lebeau \cite{GL07}, where explicit bounds on the cost are obtained under Dirichlet boundary conditions and natural geometric assumptions on $(T, M)$, by means of suitable dissipation and Carleman estimates. Et-Tahri, Barcena-Petisco, Boutaayamou and Maniar obtained similar results in different settings: \cite{ETBPBM24} for the time-space dependent gradient field with Neumann boundary conditions, and \cite{ETBPBM25} for the purely space dependent gradient field with Robin boundary conditions. On a more geometric side, for space dependent gradient flows, Laurent and Léautaud \cite{LL21} exhibited several geometric configurations on which the minimal time of uniform null control may be much larger than that of the underlying transport equation, by means of Agmon estimates and fine semiclassical heat kernel estimates. 

A fourth-order parabolic perturbation with two controls at $x=0$ has been considered by Carreño and Guzmán \cite{CG16}, where uniform controllability results is obtained by combining a dissipation estimate with a suitable Carleman estimate.
A close variant is studied by López-Garcia and Mercado \cite{LGM21}, with an extra third-order term and a single control at $x=0$, by means of complex analysis.

Towards perturbations of nonlinear models, the situation becomes more complicated due to the possible presence of singularities in finite time. Uniform global exact controllability to constant states has been obtained by Glass and Guerrero \cite{GG07} for the Burgers equation, while Laheurte \cite{Lah26} has obtained uniform null controllability results for the linearized Burgers equation around steady shocks.
For general conservation laws, Léautaud \cite{Lea12} has obtained uniform global exact results towards constant targets with the aid of two controls, exploiting the hyperbolic-parabolic nature of the problem.

A somewhat related question is that of the cost of fast controls. Lissy \cite{Lis14} obtained upper bounds on the cost of fast controls for a variety of parabolic and dispersive models, among them, some KdV equations whose structure is suitable for spectral analysis. Recently, Nguyen \cite{Ngu26:KdV} obtained optimal rates on the cost of fast controls by spectral analysis on an auxiliary system and transferring them into that with a Neumann control. On a related note, we refer to Krieger and Xiang \cite{KX21} for an analysis of the observability constant away from the critical lengths set for large enough time.

\subsection{Organization of the article} In \cref{s:preliminaries} we gather some preliminary facts on the KdV equation and control theory. In \cref{sec:obs} we prove \cref{thm:mainupper}. In \cref{s:blowup} we prove \cref{thm:mainlower}. In \cref{s:remarks} we collect some final remarks and \cref{appendix} contains some auxiliary lemmas.

\subsection*{Acknowledgments} This research has been funded in whole or in part by the French National Research Agency (ANR) as part of the QuBiCCS project \href{https://doi.org/10.67599/ANR-24-CE40-3008}{ANR-24-CE40-3008}.

\subsection*{AI disclosure} Claude Opus 5.5 (Anthropic) has been used for assistance on some technical details, particularly on the derivation of the lower bounds leading to the sharp rate \eqref{eq:cost-sharp-rate}, and for proofreading of this manuscript. The author takes full responsibility for all mathematical arguments and their presentation.

\section{Preliminaries}\label{s:preliminaries}

In this section we recall some basic results on wellposedness of \eqref{eq:main-KdV} and controllability of linear PDEs in the context of the KdV equation.

\subsection{Wellposedness}
Let $M\in \R$. For $\veps>0$, let us introduce $\A_\veps z=-\veps z'''+Mz'$ with domain
\begin{align*}
    \D(\A_\veps)=\Big\{z\in H^3(0, L)\ |\ z(0)=z(L)=z'(L)=0\Big\}.
\end{align*}
For $z\in \D(\A_\veps)$, a direct integration by parts shows that $\A_\veps$ is dissipative,
\begin{align}\label{ineq:Adissip}
    \inn{\A_\veps z, z}_{L^2(0, L)}=\int_0^L (-\veps z'''+Mz')zdx=\frac{\veps}{2}|z'|^2\Big|_{0}^L=-\frac{\veps}{2}|z'(0)|^2.
\end{align}
We identify its adjoint $\A_\veps^*$, which is given by $\A_\veps^*\vp=\veps\vp'''-M\vp'$ with domain
\begin{align*}
    \D(\A_\veps^*)=\Big\{\vp\in H^3(0, L)\ |\ \vp(0)=\vp(L)=\vp'(0)=0\Big\}.
\end{align*}
A similar computation shows that $\A^*$ is dissipative,
\begin{align}\label{ineq:A*dissip}
    \inn{\A_\veps^* \vp, \vp}_{L^2(0, L)}=-\frac{\veps}{2}|\vp'(L)|^2.
\end{align}
By Lumer-Phillips, both $\A_\veps$ and $\A_\veps^*$ generate a strongly continuous semigroup of contractions $(S_\veps(t))_{t\geq 0}$ and $(S_\veps^*(t))_{t\geq 0}$ on $L^2(0, L)$, respectively. Note that the domains $\D(\A_\veps)$ and $\D(\A_\veps^*)$ are independent of $\veps>0$, so we will drop $\veps$ from notation of the domains from now on. 

Let us recall the notion of (weak) solutions employed for boundary controlled systems such as \eqref{eq:main-KdV} at low regularity.

\begin{definition}\cite[Definition 2.21]{Cor07}
    For $y_0\in L^2(0, L)$ and $u\in L^2(0, T)$, we say that $y\in C([0, T], L^2(0, L))$ is a solution of \eqref{eq:main-KdV} if, for every $t\in [0, T]$ and $\phi\in C^3([0, t]\times [0, L])$ with $\phi(s, 0)=\phi(s, L)=\phi_x(s, 0)=0$ for every $s\in [0, t]$, one has
    \begin{align*}
        -\int_0^t\int_0^L (\phi_t+\veps\phi_{xxx}-M\phi_x)ydxds+\inn{y(t,\cdot), \phi(t, \cdot)}_{L^2(0, L)}=\veps\int_0^t u(s)\phi_x(s, L)ds+\inn{y_0,\phi(0, \cdot)}_{L^2(0, L)}.
    \end{align*}
\end{definition}

Here below, we record a well-known wellposedness result for \eqref{eq:main-KdV} for fixed $\veps>0$ due to Rosier \cite[Section 3]{Ros97}, showing that solutions to \eqref{eq:main-KdV} enjoy an extra $L^2(0, T, H^1(0, L))$ regularity and its trace $y_x(\cdot, 0)$ is well-defined at low regularity.

\begin{proposition}\label{prop:wellposed}
    Let $T>0$. For every $\veps>0$, for any $y_0\in L^2(0, L)$ and $u\in L^2(0, T)$ there exists a unique solution $y$ of \eqref{eq:main-KdV} which belongs to $X_T:=C^0([0, T], L^2(0, L))\cap L^2(0, T; H^1(0, L))$ and whose flow map $(y_0, u)\mapsto y$ is linear continuous. Moreover, $y_x(\cdot, 0)$ makes sense in $L^2(0, T)$, it holds
    \begin{align}\label{ineq:y-dissip}
            \norm{y(T, \cdot)}_{L^2(0, L)}^2+\veps\int_0^T |y_x(t, 0)|^2dt=\norm{y_0}_{L^2(0, L)}^2+\veps\int_0^T |u(t)|^2dt,
    \end{align}
    and there exists $C=C(T, M, L)>0$ such that
    \begin{align}\label{ineq:y-wp-ctrl}
        \norm{y}_{C^0([0, T], L^2(0, L))}^2+\veps\big(\norm{y_x}_{L^2(0, T; L^2(0, L))}^2+\norm{y_x(\cdot, 0)}_{L^2(0, T)}^2\big)\leq C\big(\norm{y_0}_{L^2(0, L)}^2+\veps \norm{u}_{L^2(0, T)}^2\big).
    \end{align}
\end{proposition}
\begin{proof}
    The well-posedness follows by a classical lifting procedure of the boundary data, semigroup theory and a density argument, which yields a unique solution $y\in C^0([0, T], L^2(0, L))$; see \cite[Theorem 2.23]{Cor07}.
    Assume $y_0\in \D(\A)$ and $u\in C^2([0, T])$ with $u(0)=0$, and pick $q\in C^3(\overline{Q_T})$. Multiplying \eqref{eq:main-KdV} by $qy$ and integrating by parts in $[0, s]\times [0, L]$ for $s\in [0, T]$, we get
    \begin{align*}
        3\int_0^s\int_0^L \veps q_x|y_x|^2+\int_0^L q|y|^2\Big|_{0}^s=\int_0^s\int_0^L (q_t+\veps q_{xxx}-Mq_x)|y|^2+\int_0^s \veps q|y_x|^2\Big|_{0}^L.
    \end{align*}
    If we choose $q\equiv 1$ and $q(x)=x$, we get
    \begin{align*}
        \int_0^L |y(s, x)|^2dx+\veps \int_0^s |y_x(t, 0)|^2dt&=\int_0^L |y_0(x)|^2dx+\veps\int_0^s |u(t)|^2dt,\\
        \int_0^s\int_0^L \big(3\veps|y_x|^2+M|y|^2\big)dxdt+\int_0^L x|y(s, x)|^2dx&=\int_0^L x|y_0(x)|^2dx+\veps L\int_0^s |u(t)|^2dt.
    \end{align*}
    If we pick $s=T$ in the first identity, this is exactly \eqref{ineq:y-dissip}. If we take $\sup_{s\in [0, T]}$ in the first identity and $s=T$ in the second one, combining them with some easy bounds yields \eqref{ineq:y-wp-ctrl}. The conclusion follows by a density argument.
\end{proof}

If $\Phi(t):=S_\veps^*(t)\Phi_0$ with $\Phi_0\in L^2(0, L)$, then $\Phi(t, x)=z(t, L-x)$ for $(t, x)\in Q_{T}$ where $z$ solves \eqref{eq:main-KdV} with $u=0$ and $z_0(x)=\Phi_0(L-x)$. We can then state the following direct corollary.

\begin{corollary}
    Let $T>0$ and $\veps>0$. Then the map $\Phi_0\in L^2(0, L)\mapsto \Phi(\cdot):=S_\veps^*(\cdot)\Phi_0\in X_T$ is linear continuous, $\Phi_x(\cdot, L)$ makes sense in $L^2(0, T)$ and for every $t\geq 0$,
    \begin{align}\label{ineq:S*dissip}
        \norm{\Phi(t)}_{L^2}^2-\norm{\Phi_0}_{L^2}^2=-\veps\int_0^t |\Phi_x(s, L)|^2ds.
    \end{align}
\end{corollary}

\subsection{Gramian structure} By a density argument \cite[Section 2.3.3.2]{Cor07}, the unique solution $y\in X_T$ to \eqref{eq:main-KdV} is also characterized as
\begin{align}\label{eq:def-weaksol}
    \inn{y(t), \Phi_0}_{L^2(0, L)}=\inn{y_0, S_\veps^*(t)\Phi_0}_{L^2(0, L)}+\veps\int_0^t u(s)\partial_x [S_\veps^*(t-s)\Phi_0](L)ds,\ \Phi_0\in L^2(0, L).
\end{align}
Due to the hidden regularity property \eqref{ineq:S*dissip}, the map $\O_t^\veps: \Phi_0\in L^2(0, L)\mapsto \sqrt{\veps}\Phi_x(\cdot, L)_{|_{(0, t)}}\in L^2(0, t)$ is linear and bounded, so the integral term above makes sense and defines the operator $L_t^\veps: L^2(0, t)\to L^2(0, L)$ through duality
\begin{align}\label{eq:def-Ltveps}
    \inn{L_t^\veps u, \Phi_0}_{L^2(0, L)}=\veps\int_0^t u(s)\partial_x [S_\veps^*(t-s)\Phi_0](L)ds,\ \Phi_0\in L^2(0, L).
\end{align}
This justifies the Duhamel-like formula $y(t)=S_\veps(t)y_0+L_t^\veps u,~t\in [0, T]$, understood in the weak sense \eqref{eq:def-weaksol}. Moreover, if we introduce the adjoint map $\mc{C}_t^\veps=(\O_t^\veps)^*\in \mc{L}(L^2(0, t), L^2(0, L))$ and $\mc{R}_t\in \mc{L}(L^2(0, t))$ characterized through $(\mc{R}_t u)(s)=u(t-s),s\in (0, t)$, then by \eqref{eq:def-Ltveps} we have $L_t^\veps=\sqrt{\veps}\mc{C}_t^\veps\mc{R}_t$.
Let us introduce the operator $\G_t^\veps:=L_t^\veps (L_t^\veps)^*$, known as the controllability Gramian. Note that $\mc{R}_T$ is a unitary involution, that is, $\mc{R}_T=\mc{R}_T^*$ and $\mc{R}_T^2=I$. Therefore, $(L_T^\veps)^*=\sqrt{\veps}\mc{R}_T(\mc{C}_T^\veps)^*$ and thus
\begin{align}\label{eq:Gramian-id}
    \G_T^\veps=L_T^\veps (L_T^\veps)^*=\veps \mc{C}_T^\veps\mc{R}_T^2(\mc{C}_T^\veps)^*=\veps\mc{C}_T^\veps(\mc{C}_T^\veps)^*=\veps\big(I-S_\veps(T)S_\veps^*(T)\big),
\end{align}
where the last identity follows by writing \eqref{ineq:S*dissip} in terms of the corresponding operators involved.

Let us introduce $\sigma_\veps(t):=\norm{S_\veps(t)}_{\L(L^2(0, L))}=\norm{S_\veps^*(t)}_{\L(L^2(0, L))}$. The following characterization is inspired by that of Tucsnak-Weiss \cite[Proposition 3.2]{TW03}, which proves a similar equivalence in between exact controllability of conservative systems and the fact that the semigroup bound at time $T$ is $<1$. Although exact controllability for the KdV equation is usually a separate problem due to the $L^2(0, T, H^1(0, L))$ smoothing effect, this actually depends on where the control is located and the sign of the transport. The fact that the KdV with a Neumann control satisfies a kind of conservation law \eqref{ineq:y-dissip} is what led us to this characterization: it becomes a dissipation estimate when aiming for null controllability, hence providing the Gramian structure \eqref{eq:Gramian-id}. The proof below is a small adaptation of this idea in the usual context of null controllability, see \cite[Section 2.3.2, Theorem 2.4]{Cor07}.

\begin{proposition}\label{prop:cost-formula}
    Let $\veps>0$ and $M\in \R$. The system \eqref{eq:main-KdV} is null controllable in time $T>0$ if and only if $\sigma_\veps(T)<1$, in which case, we have the explicit cost characterization
    \begin{align*}
        \kC_{\mathrm{cost}}(\veps, T)=\dfrac{1}{\sqrt{\veps}}\dfrac{\sigma_\veps(T)}{\sqrt{1-\sigma_\veps(T)^2}}.
    \end{align*}
    The null control of minimal norm for $y_0\in L^2(0, L)$ is $u^*:=-\veps^{-1/2}\mc{R}_T\O_T^\veps(I-S_\veps(T)S_\veps^*(T))^{-1}S_\veps(T)y_0$.
\end{proposition}
\begin{proof}
    Let $\veps>0$ and assume that \eqref{eq:main-KdV} is null controllable in time $T>0$. Then, for every $y_0\in L^2(0, L)$ there exists a control $u\in L^2(0, T)$ such that
    \begin{align*}
        y(T)=S_\veps(T)y_0+L_T^\veps u=0,
    \end{align*}
    meaning that $L_T^\veps u=-S_\veps(T)y_0$. Therefore, $\big\{u\in L^2(0, T)\ |\ L_T^\veps u=-S_\veps(T)y_0\big\}$ is nonempty and it is a closed affine subspace of $L^2(0, T)$. Moreover, its element of minimal norm $u^{\min}(y_0)$ is the unique null control lying on $(\ker L_T^\veps)^\perp$, meaning that $y_0\mapsto u^{\min}(y_0)$ is linear and closed, hence bounded by the closed graph theorem. By definition, $\kC_{\mathrm{cost}}(\veps, T)<+\infty$. By the Gramian identity \eqref{eq:Gramian-id} and the dissipation identity \eqref{ineq:S*dissip}, for any $\Phi_0\in L^2(0, L)$,
    \begin{align*}
        \norm{(L_T^\veps)^*\Phi_0}_{L^2(0, T)}^2=\veps\big(\norm{\Phi_0}_{L^2(0, L)}^2-\norm{S_\veps^*(T)\Phi_0}_{L^2(0, L)}^2\big).
    \end{align*}
    If $\kC_{\mathrm{cost}}(\veps, T)\leq K$ for some $K\in [0, +\infty)$, by applying Douglas lemma \cref{lem:douglas} (with $F=-S_\veps(T)$ and $G=L_T^\veps$) we have for any $\Phi_0\in L^2(0, L)$,
    \begin{align*}
        \norm{S_\veps^*(T)\Phi_0}_{L^2(0, L)}^2\leq \veps K^2\big(\norm{\Phi_0}_{L^2(0, L)}^2-\norm{S_\veps(T)^*\Phi_0}_{L^2(0, L)}^2\big),
    \end{align*}
    which implies that
    \begin{align*}
        \norm{S_\veps(T)^*\Phi_0}_{L^2(0, L)}^2\leq \dfrac{\veps K^2}{1+\veps K^2}\norm{\Phi_0}_{L^2(0, L)}^2<\norm{\Phi_0}_{L^2(0, L)}^2,
    \end{align*}
    and by the definition of $\sigma_\veps(T)$, recalling that $\norm{S_\veps(T)}=\norm{S_\veps^*(T)}$, we get $\sigma_\veps(T)<1$. Note that all the arrows can be reversed, and so we get the equivalence statement.
    
    Now, the previous bounds imply
    \begin{align*}
        \dfrac{1}{\veps}\dfrac{\sigma_\veps(T)^2}{1-\sigma_\veps(T)^2}\leq K^2,
    \end{align*}
    and by minimizing over admissible $K$ we get the desired identity for the cost. The formula for $u^*$ is the usual minimal-norm solution $u^*=-(L_T^\veps)^*(\G_T^\veps)^{-1}S_\veps(T)y_0$ with $(L_T^\veps)^*=\sqrt{\veps}\mc{R}_T\O_T^\veps$ and \eqref{eq:Gramian-id}.
\end{proof}

\begin{remark}\label{rk:exact}
    Since $\G_T^\veps=\veps\big(I-S_\veps(T)S_\veps^*(T)\big)$ is coercive if and only if $\sigma_\veps(T)<1$, the system \eqref{eq:main-KdV} is exactly controllable in time $T$ if and only if it is null controllable in time $T$. This is the aforementioned Tucsnak-Weiss mechanism.
\end{remark}

\section{Uniform observability: upper bound and decay rate}\label{sec:obs}

\subsection{Airy function kernel}\label{app:airy} Let us consider the linear KdV equation on the line,
\begin{align}\label{eq:KdV-line}
\left\{\begin{array}{rc}
    v_t+v_{xxx}=0,& (t, x)\in \R^+\times \R,\\
    v(0, x)=v_0(x), & x\in \R.
\end{array}\right.
\end{align}
By taking Fourier transform we have $v(t, x)=\V(t) v_0(x)$, where $(\V(t))_{t\in \R}$ is a unitary group, given for $t>0$ by the convolution with the kernel
\begin{align*}
    K(t, x)=\dfrac{1}{(3 t)^{1/3}}\Ai\left(\dfrac{x}{(3t)^{1/3}}\right)
\end{align*}
where $\Ai$ denotes the Airy function, defined for $X\in \R$ as the (oscillatory) integral
\begin{align*}
    \Ai(X)=\dfrac{1}{2\pi}\int_{-\infty}^\infty e^{i(X\xi+\xi^3/3)}d\xi.
\end{align*}
We recall the following decay properties of the Airy function.
\begin{lemma}\label{app:lem:Airy-bounds}
    There exists $C_{\Ai},~c_{\Ai}>0$ such that
    \begin{align*}
        |\Ai(X)|\leq C_{\Ai},\quad X\in \R,\\
        \Ai(X)\leq C_{\Ai}e^{-\frac{2}{3}X^{3/2}},\quad X\geq 0,\\
        \Ai(X)\geq c_{\Ai}X^{-1/4}e^{-\frac{2}{3}X^{3/2}},\quad X\geq 1.
    \end{align*}    
\end{lemma}
\begin{proof}
    These bounds follow from the continuity and positivity of $\Ai$ on $[0, \infty)$, its boundedness on $\R$, and the asymptotic expansion of the Airy function: for $X>0$,
    \begin{align*}
        \Ai(X)\sim\dfrac{1}{2\pi}X^{-1/4}e^{-\frac{2}{3}X^{3/2}}\sum_{k=0}^\infty (-9)^{-k}\dfrac{\Gamma(3k+1/2)}{(2k)!}X^{-\frac{3}{2}k},
    \end{align*}
    see \cite[Chapter VII, Eq. (7.6.20)]{Hor:LPDE1}.
\end{proof}

On $L^2(\R)$, let $w(t, \cdot)=\U_\veps(t)w_0$ be the solution of
\begin{align}\label{eq:KdV-line-veps}
\left\{\begin{array}{rc}
    w_t+\veps w_{xxx}-Mw_x=0,& (t, x)\in \R^+\times \R,\\
    w(0, x)=w_0(x), & x\in \R,
\end{array}\right.
\end{align}
that is, $(\U_\veps(t))_{t\in \R}$ is the unitary group defined for $t>0$ by convolution with kernel
\begin{align*}
    G_\veps(t, x)=\dfrac{1}{(3\veps t)^{1/3}}\Ai\left(\dfrac{x+Mt}{(3\veps t)^{1/3}}\right).
\end{align*}
For $\ell\in \R$ and $s>0$ we set,
\begin{align*}
    \beta(\ell, s):=\dfrac{2}{3\sqrt{3}}\dfrac{(\ell_+)^{3/2}}{s^{1/2}},\quad \ell_+:=\max\{\ell, 0\}.
\end{align*}
Observe that $\tfrac{2}{3}X^{3/2}=\tfrac{1}{\sqrt{\veps}}\beta(\ell, s)$ when $X=\ell/(3\veps s)^{1/3}$ and $\ell\geq 0$. The following lemma establishes suitable decay for solutions of \eqref{eq:KdV-line-veps} with compactly supported initial data.

\begin{lemma}\label{app:lem:line-backwards}
    Let $w_0\in C_c^\infty(\R)$ with $\supp w_0\subset [x_0, +\infty)$. Then for every $y\in \R$, $s>0$ and for $k\in \{0, 1\}$ it holds
    \begin{align*}
        |\partial_y^k(\U_\veps(-s)w_0)(y)|\leq C_{\Ai}(3\veps s)^{-1/3}e^{-\beta(x_0-y+Ms, s)/\sqrt{\veps}}\norm{w_0^{(k)}}_{L^1(\R)},
    \end{align*}
    where $\beta$ is defined above.
\end{lemma}
\begin{proof}
    Since $\U_\veps(-s)=\U_\veps(s)^*$ and the kernel $G_\veps$ is real, we get
    \begin{align*}
        (\U_\veps(-s)w_0)(y)=\int_{\R} G_\veps(s, x-y)w_0(x)dx=\dfrac{1}{(3\veps s)^{1/3}}\int_\R \Ai\left(\dfrac{x-y+Ms}{(3\veps s)^{1/3}}\right)w_0(x)dx.
    \end{align*}
    Consider first $k=0$. For $x\geq x_0$, the argument of $\Ai$ is at least $X_0:=(x_0-y+Ms)/(3\veps s)^{1/3}$, and we then identify two cases. If $X_0\geq 0$, then the exponential decay bound of \cref{app:lem:Airy-bounds} plus the monotonicity of $X\mapsto e^{-\frac{2}{3}X^{3/2}}$ yields the desired upper bound, since $\tfrac{2}{3}X_0^{3/2}=\tfrac{1}{\sqrt{\veps}}\beta(x_0-y+Ms, s)$. If $X_0<0$, then $\beta(x_0-y+Ms, s)=0$ and we only use $|\Ai|\leq C_{\Ai}$. For $k=1$, we first note that $\partial_y G_\veps(s, x-y)=-\partial_x G_\veps(s, x-y)$, then the bound follows by integrating by parts and using that $\supp\omega_0'\subset [x_0, +\infty)$ as for $k=0$.
\end{proof}

\subsection{Exponential dissipation on a bounded domain}
Below we recall the exponential dissipation estimate for solutions to the uncontrolled KdV due to Glass and Guerrero \cite[Proposition 3.2]{GG09:diff-disp-KdV}. As it will be seen below, this result provides a bounded domain analogue to the decay given by the Airy function kernel for the KdV on the whole line.

\begin{proposition}\label{prop:exp-dissipation}
    Let $\veps>0$, $M\in \R$, $\kappa\geq 0$ and set $M_\veps:=M+\tfrac{3\pi^2\veps}{L^2}$. For any $z_0\in L^2(0, L)$ and $t\geq 0$, it holds
    \begin{align*}
        \int_0^L e^{\kappa x}|S_\veps(t)z_0|^2dx\leq \exp\Big(-\kappa t\Big(M_\veps-\frac{\veps\kappa^2}{4}\Big)\Big)\int_0^L e^{\kappa x}|z_0|^2dx.
    \end{align*}
\end{proposition}
\begin{proof}
    By density it suffices to take $z_0\in \D(\A)$, and let us set $z(t):=S_\veps(t)z_0$. Integrations by parts lead us to
    \begin{align*}
        \int_0^L e^{\kappa x}zz_{xxx}dx&=\dfrac{3}{2}\kappa\int_0^L e^{\kappa x}z_x^2dx-\dfrac{\kappa^3}{2}\int_0^L e^{\kappa x}z^2dx+\dfrac{1}{2}|z_x(t, 0)|^2,\\
        \int_0^L e^{\kappa x}zz_x dx&=-\dfrac{\kappa}{2}\int_0^L e^{\kappa x}z^2dx.
    \end{align*}
    If we define $\E_\kappa(t):=\int_0^L e^{\kappa x}|z(t, x)|^2dx$, by the previous computations
    \begin{align*}
        \E_\kappa'(t)&=2\int_0^L e^{\kappa x}z\big(-\veps z_{xxx}+Mz_{x}\big)dx\\
        &=-3\veps\kappa\int_0^L e^{\kappa x}|z_x|^2+(\veps\kappa^3-M\kappa)\E(t)-\veps|z_x(t, 0)|^2\\
        &\leq \Big(-\dfrac{3}{4}\veps\kappa^3-\dfrac{3\pi^2}{L^2}\veps\kappa+\veps\kappa^3-M\kappa\Big)\E_\kappa(t),
    \end{align*}
    where we used the weighted Poincaré estimate \cref{lem:poincare-weighted} and dropped the nonpositive term $-\veps|z_x(t, 0)|^2$. Since $t=0$ corresponds to the equality, by rearranging the bracket above, a classical Grönwall estimate finishes the proof.
\end{proof}

Now we establish suitable decay using the exponential dissipation estimate of \cref{prop:exp-dissipation} for suitable compactly supported data. This will be used to deduce the claimed sharp decay rate for the cost in the uniform dispersion limit.

\begin{lemma}\label{app:lem:weighted-trace}
    Let $\omega_{\max}>0$ and $0<y_0<L$. There exists a constant $C=C(\omega_{\max}, M, L)>0$ such that, for any $z_0\in C_c^\infty(0, L)$ with $\supp z_0\subset (0, y_0]$, for every $\veps\in (0, 1]$, $t\geq 0$, $\omega\in [0, \omega_{\max}]$, $j\in \{0, 1, 2\}$ and $p_0\in \{0, L\}$ it holds
    \begin{align*}
        |\partial_x^j (S_\veps(t)z_0)(p_0)|\leq C\veps^{-7/2} \exp\left(-\dfrac{1}{\sqrt{\veps}}\big[\omega(p_0-y_0+Mt)-t\omega^3\big]\right)\big(\norm{z_0}_{L^2(0, L)}+\norm{\A z_0}_{L^2(0, L)}\big),
    \end{align*}
\end{lemma}
\begin{proof}
    Let $z(t):=S_\veps(t)z_0$. Note that $z_0\in \D(\A_\veps^k)$ for all $k$ and $\A_\veps z(t)=S_\veps(t)\A_\veps z_0$. Let us set $\omega_\veps:=\omega/\veps^{1/2}$. Applying \cref{prop:exp-dissipation} with weight $\kappa=2\omega/\sqrt{\veps}$ to both $z_0$ and $\A_\veps z_0$, and using $M_\veps\geq M$, we get
    \begin{align*}
        \norm{e^{\omega_\veps x} z(t)}_{L^2}+\norm{e^{\omega_\veps x}\A_\veps z(t)}_{L^2}\leq 
        e^{-\omega_\veps t(M-\omega^2)+\omega_\veps y_0}
        \big(\norm{z_0}_{L^2(0, L)}+\norm{\A_\veps z_0}_{L^2(0, L)}\big),
    \end{align*}
    where we used that $\supp \A_\veps z_0\subset \supp z_0\subset (0, y_0]$. A simple calculation yields
    \begin{align*}
        \partial_x^3\big(e^{\omega_\veps x} z\big)=3\omega_\veps \partial_x^2\big(e^{\omega_\veps x} z\big)+\big(\tfrac{M}{\veps}-3\omega_\veps^2\big)\partial_x \big(e^{\omega_\veps x} z\big)+(\omega_\veps^3-M\tfrac{\omega_\veps}{\veps}\big) \big(e^{\omega_\veps x} z\big)-\tfrac{1}{\veps}e^{\omega_\veps x}\A_\veps z.
    \end{align*}
    Looking at the first three coefficients above, they are of order $O(\veps^{-1/2})$, $O(\veps^{-1})$ and $O(\veps^{-3/2})$, respectively. If we employ the interpolation inequality $\norm{\partial_x^j\big(e^{\omega_\veps x} z\big)}_{L^2(0, L)}\leq \theta\norm{\partial_x^3\big(e^{\omega_\veps x} z\big)}_{L^2(0, L)}+C_L\theta^{-j/(3-j)} \norm{e^{\omega_\veps x} z}_{L^2(0, L)}$ for $j=1, 2$ and $\theta\in (0, 1]$, with common $\theta=c\veps$ with $c=c(\omega_{\max}, M)$ small enough to absorb the third order terms, we get
    \begin{align*}
        \norm{e^{\omega_\veps x}z(t)}_{H^3}\leq C\veps^{-5/2}\big(\norm{ e^{\omega_\veps x}z(t)}_{L^2(0, L)}+\norm{e^{\omega_\veps x}\A_\veps z(t)}_{L^2(0, L)}\big).
    \end{align*}
    By Sobolev embedding $H^3(0, L)\hookrightarrow C^2([0, L])$ and using that $\partial_x^j z=e^{-\omega_\veps x}(\partial_x-\omega_\veps)^j (e^{\omega_\veps x}z)$, we get
    \begin{align*}
        |\partial_x^jz(t, p_0)|&\leq Ce^{-\omega_\veps p_0}(1+\omega_\veps)^2\norm{e^{\omega_\veps x}z(t)}_{H^3}\\
        &\leq C\veps^{-7/2} e^{-\omega_\veps p_0}\big(\norm{e^{\omega_\veps x}z(t)}_{L^2(0, L)}+\norm{e^{\omega_\veps x}\A_\veps z(t)}_{L^2(0, L)}\big)\\
        &\leq C\veps^{-7/2}e^{-\omega_\veps p_0}e^{-\omega_\veps t(M-\omega^2)+\omega_\veps y_0}\big(\norm{z_0}_{L^2(0, L)}+\norm{\A_\veps z_0}_{L^2(0, L)}\big),
    \end{align*}
    and rearranging the exponent we get the desired estimate.
\end{proof}

\subsection{Uniform observability}

Following \cite{GG09:diff-disp-KdV}, in \cite{CL23} this exponential dissipation is employed along with a suitable Carleman estimate to give an upper bound on $\kC_{\mathrm{cost}}(\veps, T)$ with two active controls at $x=L$. Furthermore, by a careful tracking of the Carleman estimates constants, this is proved to hold for $T\geq 24.31 L/M$. Here below we show that there is a simpler and more elementary proof with one active Neumann control based on the cost characterization given by \cref{prop:cost-formula}. Moreover, exploiting the decay of the Airy kernel and the exponential dissipation, we provide a sharp decay rate in the uniform null controllability limit.

\begin{proof}[Proof of \cref{thm:mainupper}] We divide the proof into four steps into four easier follow up of the arguments.

    \paragraph{\textit{Step 1 - Upper bound}} Since $1\leq e^{\kappa x}\leq e^{\kappa L}$ on $[0, L]$ for $\kappa>0$, employing \cref{prop:exp-dissipation} we get
    \begin{align*}
        \sigma_\veps(T)^2\leq \exp\Big(\kappa L-\kappa T\Big(M_\veps-\dfrac{\veps\kappa^2}{4}\Big)\Big)\leq \exp\Big(\kappa L-\kappa T\Big(M-\dfrac{\veps\kappa^2}{4}\Big)\Big).
    \end{align*}
    since $M\leq M_\veps$ for every $\veps>0$. Since $TM>L$, the map $\kappa\mapsto -\kappa(TM-L)+\veps\kappa^3\tfrac{T}{4}$ attains its minimum on $(0, +\infty)$ at
    \begin{align*}
        \kappa^*=\dfrac{2}{\sqrt{3}}\left(\dfrac{TM-L}{\veps T}\right)^{1/2},
    \end{align*}
    from which follows
    \begin{align*}
        \sigma_\veps(T)^2\leq \exp\left(-\frac{4}{3\sqrt{3}} \frac{(M T-L)^{3/2}}{\veps^{1/2}T^{1/2}}\right)<1.
    \end{align*}
    Set $\beta_T:=\tfrac{2}{3\sqrt{3}}\tfrac{(MT-L)^{3/2}}{T^{1/2}}=\beta(MT-L, T)$, so that $\sigma_\veps(T)\leq e^{-\beta_T/\sqrt{\veps}}$. By \cref{prop:cost-formula} it follows that \eqref{eq:main-KdV} is null controllable for every $\veps>0$, and for $\veps\in (0, 1]$ we get the upper bound on the cost,
    \begin{align*}
        \kC_{\mathrm{cost}}(\veps, T)^2\leq \dfrac{1}{\veps}\dfrac{1}{e^{2\beta_T/\sqrt{\veps}}-1}\leq \dfrac{1}{\veps(1-e^{-2\beta_T})}e^{-2\beta_T/\sqrt{\veps}},
    \end{align*}
    proving \eqref{ineq:cost-upper} with $C:=(1-e^{-2\beta_T})^{-1/2}$.

    \paragraph{\textit{Step 2 - A duality argument}}
    By the previous step $\sqrt{\veps}\ln\sigma_\veps(T)\leq -\beta_T$ for every $\veps>0$, therefore
    \begin{align}\label{ineq:upper-rate-cost}
        \limsup_{\veps\to 0}\sqrt{\veps}\ln \sigma_\veps(T)\leq -\frac{2}{3\sqrt{3}} \frac{(M T-L)^{3/2}}{T^{1/2}}.
    \end{align}
    To match the upper bound, inspired by the proof of \cite[Theorem 1.4]{GG09:diff-disp-KdV}, by duality we will compare a solution on $Q_T$ evolved at time $T$ from data localized near $x=L$, with that of the (backwards) KdV equation on the whole line localized near $x=0$. This leads us to find a suitable lower bound on the dominant term and upper bounds on the trace terms; we do so by exploiting the Airy function properties and the dissipation estimate of \cref{prop:exp-dissipation}.

    Let us pick $x_0, y_0\in (0, L)$ with $x_0<y_0$. Let $z_0,~w_0\in C_c^\infty(0, L)$ be nonnegative and not identically zero, with $\supp w_0\Subset (x_0, x_0+\eta)$ and $\supp z_0\Subset (y_0-\eta, y_0)$ for $\eta>0$ small. Let $z(t):=S_\veps(t)z_0$ and let $\psi(t):=\big(\U_\veps(t-T)w_0\big)_{|_{[0, L]}}$, where $\U_\veps$ is the group generated by the operator $-\veps\partial_x^3+M\partial_x$ on $L^2(\R)$ with $w_0$ extended by zero; see \cref{app:airy}. Integration by parts yields
    \begin{align*}
        \inn{z(T), w_0}_{L^2}&=\inn{z_0, \psi(0)}_{L^2}-\veps\int_0^T \big(z_{xx}(t, L)\psi(t, L)-z_{xx}(t, 0)\psi(t, 0)+z_{x}(t, 0)\psi_{x}(t, 0)\big)dt\\
        &=:\kI_\veps-\veps\kB_0-\veps\kB_L,
    \end{align*}
    where $\kB_0$ and $\kB_L$ gather the trace terms at $x=0$ and $x=L$, respectively. We want to find suitable estimates for each one of these terms.

    From now on, let us set $c_0:=x_0-y_0+TM$, which is positive since $TM>L>y_0-x_0$. If we pick $\veps$ small enough, say $\veps \in (0, c_0^3/(3T))$, using that $c_0\leq x-y+TM\leq c_0+2\eta$ on $\supp w_0\times\supp z_0$, the lower bound from \cref{app:lem:Airy-bounds} and the fact that $X\mapsto X^{-1/4}e^{-\frac{2}{3}X^{3/2}}$ is decreasing, we have
    \begin{align*}
        \kI_\veps&=\iint G_\veps(T, x-y) w_0(x)z_0(y)dxdy\\
        &\geq c_{\Ai} \big[3T(c_0+2\eta)\big]^{-1/4}\norm{z_0}_{L^1}\norm{w_0}_{L^1} \veps^{-1/4} \exp\left(-\frac{2}{3\sqrt{3}}\dfrac{(c_0+2\eta)^{3/2}}{(\veps T)^{1/2}}\right).
    \end{align*}
    We note right away that, if we let $x_0\to 0^+$, $y_0\to L^-$ and $\eta\to 0^+$, we have $(c_0+2\eta)^{3/2}\to (TM-L)^{3/2}$, which is leads to the rate we are looking for. Therefore, we now focus on obtaining suitable trace estimates at $x=0$ and $x=L$.

    \paragraph{\textit{Step 3 - Trace estimates}} For the traces at $x=0$, for each $t>0$, the map $ h_t: \omega\mapsto \omega(tM-y_0)-t\omega^3$ attains its maximum on the compact interval $[0, \omega_{\max}]$ with $\omega_{\max}\geq \sqrt{M/3}$, at $\omega_*(t):=\sqrt{(Mt-y_0)_+/(3t)}$. If $Mt\leq y_0$ then $\omega_*(t)=0$ and $h_t(0)=0$, and if $Mt>y_0$ then $h_t(\omega_*(t))=\beta(Mt-y_0, t)$. Employing \cref{app:lem:weighted-trace} with $p_0=0$ we get
    \begin{align}\label{ineq:z-decay-x=0}
        |z_x(t, 0)|+|z_{xx}(t, 0)|\leq C\veps^{-7/2}\exp\left(-\dfrac{1}{\sqrt{\veps}}\beta(Mt-y_0, t)\right).
    \end{align}
    By \cref{app:lem:line-backwards} with $y=0$ and $s=T-t$,
    \begin{align}\label{ineq:psi-decay-x=0}
        |\psi(t, 0)|+|\psi_x(t, 0)|\leq C(3\veps (T-t))^{-1/3}\exp\left(-\dfrac{1}{\sqrt{\veps}}\beta(x_0+M(T-t), T-t)\right).
    \end{align}
    Putting together \eqref{ineq:z-decay-x=0} and \eqref{ineq:psi-decay-x=0},
    \begin{align}\label{ineq:B0}
        |\kB_0|\leq C\veps^{-16/3}\int_0^T(T-t)^{-1/3}\exp\left(-\dfrac{1}{\sqrt{\veps}}\Omega_0(t)\right)dt,
    \end{align}
    where $\Omega_0(t):=\beta(Mt-y_0, t)+\beta(x_0+M(T-t), T-t)$. Note that for $Mt\leq y_0$ we have $\beta(Mt-y_0, t)=0$, so it is the factor $\psi$ that provides the decay, while for $Mt>y_0$ both factors decay.

    For the traces at $x=L$, first using \cref{app:lem:weighted-trace},
    \begin{align}\label{ineq:z-decay-x=L}
        |z_{xx}(t, L)|\leq C\veps^{-4}\exp\left(-\dfrac{1}{\sqrt{\veps}}\beta_{\max}(L-y_0+Mt, t)\right),
    \end{align}
    where $\beta_{\max}(\ell, t):=\sup_{0\leq\omega\leq \omega_{\max}}(\omega\ell-t\omega^3)$ and $\omega_{\max}$ is to be fixed below. Note that at $x=L$ we evaluate at $\ell=L-y_0+Mt$ and the maximizer of the increasing function $h_t:\omega\mapsto \omega(L-y_0+Mt)-t\omega^3$ on $[0, \infty)$ satisfies $\omega_*(t)^2=\tfrac{L-y_0}{3t}+\tfrac{M}{3}$, which blows up as $t\to 0^+$, hence we truncate the maximum to $[0, \omega_{\max}]$. So, either $\omega_*(t)\leq \omega_{\max}$, in which case the maximum of $h_t$ on $[0, \omega_{\max}]$ is attained at $\omega_*(t)$ and $\beta_{\max}=\beta$, or $\omega_*(t)>\omega_{\max}$, that is, $\ell>3t\omega_{\max}^2$, in which case
    \begin{align*}
        \beta_{\max}(L-y_0+Mt, t)=\omega_{\max}(L-y_0+Mt-t\omega_{\max}^2)>\tfrac{2}{3}\omega_{\max}(L-y_0).
    \end{align*}
    We thus set $\omega_{\max}:=\max\Big(\sqrt{M}, 2\beta(c_0, T)/(L-y_0)\Big)$. 
    
    Independently of the sign of $t\mapsto x_0-L+M(T-t)$ we apply \cref{app:lem:line-backwards} with $y=L$ and $s=T-t$ to obtain
    \begin{align}\label{ineq:psi-decay-x=L}
        |\psi(t, L)|\leq C\veps^{-1/3}(1+(T-t)^{-1/3})\exp\left(-\dfrac{1}{\sqrt{\veps}}\beta(x_0-L+M(T-t), T-t)\right).
    \end{align}
    Putting together \eqref{ineq:z-decay-x=L} and \eqref{ineq:psi-decay-x=L},
    \begin{align}\label{ineq:BL}
        |\kB_L|\leq C\veps^{-16/3}\int_0^T(1+(T-t)^{-1/3})\exp\left(-\dfrac{1}{\sqrt{\veps}}\Omega_L(t)\right)dt,
    \end{align}
    where $\Omega_L(t):=\beta_{\max}(L-y_0+Mt, t)+\beta(x_0-L+M(T-t), T-t)$.

    An analysis of the maps $t\mapsto \Omega_0(t)$ and $t\mapsto \Omega_L(t)$ on $(0, T)$ yields that
    \begin{align*}
        \delta:=\inf_{t\in (0, T)}\min\{\Omega_0(t), \Omega_L(t)\}-\beta(x_0-y_0+MT, T)>0.
    \end{align*}
    First, let us write $\beta(\ell, t)=tf(\ell/t)$ with $f(s)=\tfrac{2}{3\sqrt{3}}s_+^{3/2}$. Since $f$ is convex, $\beta$ is convex and positively $1$-homogeneous on $\R\times (0, \infty)$, we have for $\ell_i\in \R$ and $t_i>0$,
    \begin{align*}
        \beta(\ell_1+\ell_2, t_1+t_2)\leq \beta(\ell_1, t_1)+\beta(\ell_2, t_2).
    \end{align*}
    If $\ell_1+\ell_2>0$, equality holds if and only if $\ell_1/t_1=\ell_2/t_2$, given that $f$ is strictly convex on $[0, \infty)$ and vanishes on $(-\infty, 0]$. We analyze each one of these maps:
    \begin{itemize}
        \item \textit{The map $\Omega_0$.} We take $\ell_1=Mt-y_0$ and $\ell_2=x_0+M(T-t)$ so that $\ell_1+\ell_2=c_0>0$, and note that equality would force that $0=y_0/t+x_0/(T-t)>0$, which is a absurd. Therefore $\Omega_0(t)>\beta(c_0, T)$ for every $t\in (0, T)$. At the endpoints, note that $\Omega_0(0^+)=\beta(x_0+MT, T)>\beta(c_0, T)$ by monotonicity and $\Omega_0(t)\to +\infty$ as $t\to T^-$, from which follows that $\inf_{t\in (0, T)}\Omega_0(t)>\beta(c_0, T)$.
        \item \textit{The map $\Omega_L$.} We break up the analysis into two pieces, partitioned by the choice $t_1:=(L-y_0)/(3\omega_{\max}^2-M)$, which satisfies $t_1\leq \tfrac{1}{2M}(L-y_0)<T$ given that $\omega_{\max}^2\leq M$. First, for $t\in [t_1, T)$, we have $\beta_{\max}=\beta$ and a similar analysis as before with $\ell_1=L-y_0+Mt$ and $\ell_2=x_0-L+M(T-t)$ yields $\Omega_L(t)>\beta(c_0, T)$. Also, note that the second term of $\Omega_L$ vanishes for $M(T-t)<L-x_0$, so it does as we approach to $T$ and $\Omega_L(T^-)=\beta(L-y_0+MT, T)>\beta(c_0, T)$. Second, for $t\in (0, t_1)$, we have $\Omega_L(t)\geq \beta_{\max}(L-y_0+Mt, t)>\tfrac{2}{3}\omega_{\max}(L-y_0)\geq \tfrac{4}{3}\beta(c_0, T)$. Therefore, $\inf_{t\in (0, T)}\Omega_L(t)>\beta(c_0, T)$,
    \end{itemize} 
    Putting together these two lower bounds, we conclude that $\delta>0$.

    Combining the bounds \eqref{ineq:B0} and \eqref{ineq:BL}, and using that $\int_0^T (1+(T-t)^{-1/3})dt<+\infty$, we get
    \begin{align*}
        |\kB_0|+|\kB_L|\leq C\veps^{-16/3}\exp\left(-\dfrac{1}{\sqrt{\veps}}\big(\beta(x_0-y_0+MT, T)+\delta\big)\right).
    \end{align*}

    \paragraph{\textit{Step 4 - Lower bound}} By continuity, adjusting $\eta>0$ so that
    \begin{align*}
        \beta(x_0-y_0+MT+2\eta, T)\leq \beta(x_0-y_0+MT, T)+\delta/2,
    \end{align*}
    we obtain, for $\veps<\min\{1, c_0^3/(3T)\}$,
    \begin{align*}
        \inn{S_\veps(T)z_0, w_0}\geq C\veps^{-1/4}\exp\left(-\dfrac{1}{\sqrt{\veps}}\beta(x_0-y_0+MT+2\eta, T)\right)\Big(1-c\veps^{-49/12}\exp\big(-\tfrac{1}{2\sqrt{\veps}}\delta\big)\Big).
    \end{align*}
    Picking $\veps\leq \veps_0$ small enough so the bracket on the right-hand side above is $\geq 1/2$,
    \begin{align*}
        \sigma_\veps(T)\geq \dfrac{\inn{S_\veps(T)z_0, w_0}}{\norm{z_0}\norm{w_0}}\geq \dfrac{C}{2\norm{z_0}\norm{w_0}}\veps^{-1/4}\exp\left(-\dfrac{1}{\sqrt{\veps}}\beta(x_0-y_0+MT+2\eta, T)\right).
    \end{align*}
    This means that
    \begin{align*}
        \liminf_{\veps\to 0^+}\sqrt{\veps}\ln\sigma_\veps(T)\geq -\beta(x_0-y_0+MT+2\eta, T),
    \end{align*}
    and since the left-hand side above does not depend on our choice of $(x_0, y_0, \eta)$, if we take $\eta\to 0^+$ and then $x_0\to 0^+$, $y_0\to L^-$, we get
    \begin{align*}
        \liminf_{\veps\to 0^+}\sqrt{\veps}\ln\sigma_\veps(T)\geq -\beta(MT-L, T),
    \end{align*}
    which combined with \eqref{ineq:upper-rate-cost} gives
    \begin{align}\label{eq:limsigma}
        \lim_{\veps\to 0^+}\sqrt{\veps}\ln\sigma_\veps(T)=-\beta(MT-L, T).
    \end{align}
    Finally, by \cref{prop:cost-formula} we have
    \begin{align*}
        \sqrt{\veps}\ln\kC_{\mathrm{cost}}(\veps, T)=\sqrt{\veps}\ln\sigma_\veps(T)-\dfrac{\sqrt{\veps}}{2}\ln\veps-\dfrac{\sqrt{\veps}}{2}\ln \big(1-\sigma_\veps(T)^2\big),
    \end{align*}
    since the last two terms above go to zero as $\veps\to 0^+$, using the limit \eqref{eq:limsigma} we conclude the proof.
\end{proof}

\begin{remark}\label{rk:critical}
    At $T=L/M$, if we keep $M_\veps$ from the dissipation estimate \cref{prop:exp-dissipation} and pick $\kappa=2\pi/L$, we get that $\sigma_\veps(L/M)^2\leq \exp\big(-4\pi^3\veps/(ML^2)\big)$, and by \cref{prop:cost-formula}, for $\veps>0$,
    \begin{align*}
        \kC_{\mathrm{cost}}(\veps, L/M)\leq \tfrac{L\sqrt{M}}{2\pi^{3/2}}\veps^{-1}.
    \end{align*}
    Looking at the constraints in the proof above, we only need $c_0=x_0-y_0+MT>0$ and $t_1<T$, which hold for every $T\geq L/M$ since $TM\geq L>y_0-x_0$ and $t_1\leq \tfrac{1}{2M}(L-y_0)<L/M$. At the critical time $T=L/M$, we have, for every $0<x_0<y_0<L$ that $\liminf_{\veps\to 0^+}\sqrt{\veps}\ln\sigma_\veps(L/M)\geq -\beta(x_0-y_0+L, L/M)$, which combined with \eqref{ineq:upper-rate-cost} yields $\liminf_{\veps\to 0^+}\sqrt{\veps}\ln\sigma_\veps(L/M)=0$. Following the same argument above, this implies that
    \begin{align*}
        \liminf_{\veps\to 0^+}\sqrt{\veps}\ln\kC_{\mathrm{cost}}(\veps, L/M)=0,
    \end{align*}
    so the cost does not decay nor blows up exponentially at the critical time.
\end{remark}

\section{A transfer argument for the lower bound}\label{s:blowup}

Let us consider the auxiliary KdV equation
\begin{align}\label{eq:KdV-aux}
\left\{
\begin{array}{rl}
y_t+\veps y_{xxx}-My_x = 0, & (t,x)\in Q_T,\\
y(t, 0)=y(t, L)=0, & t\in (0, T),\\
y_{x}(t, L)-y_x(t, 0)= v(t), & t\in (0, T),\\
y(0, x)=y_0(x), & x\in (0, L).
\end{array}
\right.
\end{align}
Contrary to \eqref{eq:main-KdV}, the choice of boundary conditions in \eqref{eq:KdV-aux} provides a suitable framework for spectral analysis, which is what will be exploited below. To this end, we follow the ideas of Nguyen \cite{Ngu26:KdV} in the context of cost of fast controls: we obtain suitable lower bounds on the controllability cost of \eqref{eq:KdV-aux} by the moment method, and then relate these bounds to the controllability cost of the initial system \eqref{eq:main-KdV} by a well-suited choice of controls.

\begin{remark}
    In this section we use the canonical complexification $L^2(0, L; \mathbb{C})=L^2(0, L)\oplus iL^2(0, L)$, for which real linear bounded operators $T\in \mc{L}(L^2(0, L))$ extend canonically as $T(f+ig)=T(f)+iT(g)$ and their norm is preserved $\norm{T}_{\mc{L}(L^2(0, L; \mathbb{C}))}=\norm{T}_{\mc{L}(L^2(0, L))}$; see \cite{BS:71-polynomials} for further details. In the previous sections we worked with the real Hilbert space $L^2(0, L)$, but their results hold verbatim in the complex-valued setting under the obvious modifications when needed. In particular, $(S_\veps(t))_{t\geq 0}$ extends to the semigroup generated by the complexified $\A_\veps$ with domain $\D(\A)+i\D(\A)$, and $\sigma_\veps(T)$ remains unchanged, so results from one setting transfer into the other one.
\end{remark}

\subsection{Spectral analysis}

Let us introduce the operator $\A_\veps^{\per}z=-\veps z'''+Mz'$ with domain $\D(\A_\veps^\per)\subset L^2(0, L)$ defined by
\begin{align*}
    \D(\A_\veps^{\per}):=\Big\{z\in H^3(0, L)\ \big|\ z(0)=z(L)=0,\ z'(0)=z'(L)\Big\}.
\end{align*}
A simple integration by parts yields, for every $z, \vp\in \D(\A_\veps^{\per})$,
\begin{align*}
    \inn{\A_\veps^\per z, \vp}+\inn{z, \A_\veps^\per \vp}=0.
\end{align*}
It is not difficult to see that $\A_\veps^\per$ is skew-adjoint with compact resolvent, meaning that its spectrum consists only of eigenvalues, and is a discrete subset of $i\R$. In the following, we will drop $\veps$ as a subscript in the new notation to be introduced. For $\al\in \R$ let us set $\omega_\al:=\sqrt{3\al^2+M/\veps}$ and
\begin{align*}
    \F(\al)=\omega_\al\cosh(\omega_\al L)\cos(\al L)+3\al\sinh(\omega_\al L)\sin(\al L)-\omega_\al\cos(2\al L)
\end{align*}

\begin{lemma}\label{lem:spectral}
    The eigenvalues of $\A_\veps^\per$ are $\pm i\ld(\al)$, where $\ld(\al):=8\veps\al^3+2M\al$ and $\al>0$ ranges over the positive zeros of $\F$. Each eigenvalue is simple, the eigenfunction associated to $i\ld(\al)$ is
    \begin{align*}
        \vp_{\al}(x)&=e^{2i\al x}-\dfrac{e^{-i\al x}}{\sinh(\omega_\al L)}\big(\sinh(\omega_\al(L-x))+e^{3i\al L}\sinh(\omega_\al x)\big),
    \end{align*}
    and that of $-i\ld(\al)$ is $\overline{\vp_\al}$
    where $\al_k$ is the unique zero of $\F(\al_k)=0$ located in $\big(k\tfrac{\pi}{L}, (k+1)\tfrac{\pi}{L}\big)$.
\end{lemma}
\begin{proof}
    We closely follow \cite[Proposition 2.1]{CC09}. The eigenfunction equation $\A_\veps^\per\vp=i\ld\vp$ is
    \begin{align*}
        \left\{\begin{array}{cc}
        -\veps\vp'''+M\vp'=i\ld\vp,  & x\in (0, L), \\
        \vp(0)=\vp(L)=0,\\
        \vp'(0)=\vp'(L).         & 
        \end{array}\right.
    \end{align*}
    Since $M>0$, to each $\ld\in \R$ there is a unique $\al\in \R$ such that $\ld=8\veps\al^3+2M\al$, so we can factor the characteristic polynomial
    \begin{align*}
        0=\veps z^3-Mz+i\ld(\al)=\veps(z-2i\al)((z+i\al)^2-\omega_\al^2),
    \end{align*}
    which gives the three distinct roots
    \begin{align*}
        z_0=2i\al,\quad z_1=\sqrt{3\al^2+M/\veps}-i\al,\quad z_2=-\sqrt{3\al^2+M/\veps}-i\al.
    \end{align*}
    Then, for $\omega_\al=\sqrt{3\al^2+M/\veps}$,
    \begin{align*}
        \vp_\al(x)=c_1e^{2i\al x}+e^{-i\al x}\big(c_2\cosh(\omega_\al x)+c_3\sinh(\omega_\al x)\big).
    \end{align*}
    From $\vp_\al(0)=0$ we have $c_1+c_2=0$ and from $\vp_\al(L)=0$ we have $c_1(e^{3i\al L}-\cosh(\omega_\al L))+c_3\sinh(\omega_\al L)=0$. This means that $c_2$ and $c_3$ are determined by $c_1$, meaning that necessarily $c_1\neq 0$ for a nontrivial solution. Hence,
    \begin{align*}
        \vp_\al(x)=c_1 \left(e^{2i\al x}-\frac{e^{-i\al x}}{\sinh(\omega_\al L)}\big[\sinh(\omega_\al(L-x))+e^{3i\al L}\sinh(\omega_\al x)\big]\right).
    \end{align*}
    Without loss of generality, we assume that $c_1=1$. A simple computation yields
    \begin{align*}
        e^{-i\al L}\big(\vp_\al'(L)-\vp_\al'(0)\big)=-\dfrac{2\F(\al)}{\sinh(\omega_\al L)},
    \end{align*}
    so that $\vp_\al\in \D(\A_\veps^\per)$ if and only if $\F(\al)=0$. If we set $\omega_k:=\omega\big(k\tfrac{\pi}{L}\big)$, we have that
    \begin{align*}
        \F\big(k\tfrac{\pi}{L}\big)&=\omega_k\cosh(\omega_k L)\cos(k\pi)+3k\tfrac{\pi}{L}\sinh(\al_k L)\sin(k\pi)-\omega_k\cos(2k\pi)\\
        &=\omega_k\big[\cosh(\omega_k L)(-1)^k-1\big],
    \end{align*}
    and since $\cosh(\omega_k L)>1$, $\F$ alternates sign with $\F\big(k\tfrac{\pi}{L}\big)>0$ for even $k$ and $\F\big(k\tfrac{\pi}{L}\big)<0$ for odd $k$. By the intermediate value theorem we have that $\al_k\in \big(k\tfrac{\pi}{L}, (k+1)\tfrac{\pi}{L}\big)$. A monotonicity analysis of the map $\al\mapsto \F(\al)$ shows that each $\al_k$ is unique within each $\big(k\tfrac{\pi}{L}, (k+1)\tfrac{\pi}{L}\big)$; we omit this. Since $\F$ is even and $\F(0)>0$, we have that $0$ is not an eigenvalue, $\vp_{-\al}=\overline{\vp_\al}$ and $\ld(-\al)=-\ld(\al)$.
\end{proof}

Below we provide a bound on the first normalized eigenfunction with respect to the dispersion parameter $\veps$.

\begin{lemma}\label{lem:eigen-bound}
    Let $\psi_0=\vp_{\al_0}/\norm{\vp_{\al_0}}_{L^2}$ denote the first normalized eigenfunction of $\A_\veps^\per$, where $\al_0$ is the smallest positive zero of $\F$, which lies in $I_0$. There exists $\veps_0=\veps_0(L, M)$ such that for every $\veps\in (0, \veps_0)$ it holds
    \begin{align*}
        \veps|\psi_0'(L)|\leq 2\sqrt{\dfrac{\veps M}{L}},
    \end{align*}
\end{lemma}
\begin{proof}
    As before, by a simple computation we have
    \begin{align*}
        \vp_\al'(L)=e^{2i\al L}\big(3i\al-\omega_\al\coth(\omega_\al L)\big)+\dfrac{\omega_\al e^{-i\al L}}{\sinh(\omega_\al L)}.
    \end{align*}
    Using the triangle inequality and that $\coth(\omega_\al L)\geq 1$, we get
    \begin{align*}
        |\vp_\al'(L)|
        \leq \sqrt{9\al^2+\omega_\al^2}\coth(\omega_\al L)+\dfrac{\omega_\al}{\sinh(
        \omega_\al L)}
        \leq \sqrt{\omega_\al^2+9\al^2}\coth\left(\dfrac{\omega_\al L}{2}\right).
    \end{align*}
    If we denote
    \begin{align*}
        h(x):=\dfrac{1}{\sinh(\omega_\al L)}\big(\sinh(\omega_\al (L-x))+e^{3i\al L}\sinh(\omega_\al x)\big),
    \end{align*}
    we have
    \begin{align*}
        \int_0^L|h(x)|dx&\leq \int_0^L \dfrac{\sinh(\omega_\al (L-x))+\sinh(\omega_\al x)}{\sinh(\omega_\al L)}dx\\ &=\int_0^L \dfrac{\cosh(\omega_\al(x-L/2))}{\cosh(\omega_\al L/2)}dx=\dfrac{2}{\omega_\al}\tanh\left(\dfrac{\omega_\al L}{2}\right).
    \end{align*}
    Therefore, since $|\tanh(s)|\leq 1$ for every $s\in \R$, we get
    \begin{align*}
        \norm{\vp_\al}_{L^2}^2=L-2\Re\int_0^L e^{3i\al x}\overline{h(x)}dx+\norm{h}_{L^2}^2\geq L-2\int_0^L |h(x)|dx\geq L-\dfrac{4}{\omega_\al}.
    \end{align*}
    Picking $\al=\al_0$, since $0<\al_0<\pi/L$ and $\omega_0=\sqrt{3\al_0^2+M/\veps}\geq \sqrt{M/\veps}$, putting together the two previous bounds and using that $s\mapsto \coth(s)$ is decreasing on $\R^+$, we get
    \begin{align*}
        \veps|\psi_0'(L)|=\veps\dfrac{|\vp_{\al_0}'(L)|}{\norm{\vp_{\al_0}}_{L^2}}&\leq \veps \dfrac{\sqrt{\omega_0^2+9\al_0^2}\coth\big(\omega_0L/2\big)}{\sqrt{L-4/\omega_0}}\\
        &\leq \veps \dfrac{\sqrt{12\pi^2/L^2+M/\veps}\coth\big(\tfrac{L}{2}\sqrt{M/\veps}\big)}{\sqrt{L-4/(\sqrt{M/\veps})}}=K\big(L\sqrt{M/\veps}\big)\sqrt{\dfrac{\veps M}{L}},
    \end{align*}
    where for $\mu>4$, we set
    \begin{align*}
        K(\mu):=\dfrac{\sqrt{1+12\pi^2/\mu^2}\coth\big(\frac{\mu}{2}\big)}{\sqrt{1-4/\mu}}.
    \end{align*}
    Since $\mu\mapsto K(\mu)$ is decreasing on $(4, \infty)$, and, for instance, we can verify that $K(10)\leq 2$, the desired bound follows by picking $\veps_0:=L^2M/100$.
\end{proof}

Below we record the classical unique continuation property for eigenfunctions that one encounters when studying observability properties of the KdV equation. It is at this point in the compactness-uniqueness argument where the critical length phenomenon for \eqref{eq:main-KdV} with $\veps=1$ and $M=-1$ emanates in \cite[Lemma 3.5]{Ros97}. Here we do not encounter it due to the sign of the transport.

\begin{lemma}\label{app:lem:UCP}
    Let $L>0$, $M>0$ and $\veps>0$. If $\mu\in\mathbb{C}$ and $\vp\in H^3(0, L)$ satisfies
    \begin{align*}
        \left\{\begin{array}{cc}
        -\veps \vp'''+M\vp'-\mu \vp=0,     & x\in (0, L), \\
        \vp(0)=\vp(L)=\vp'(0)=\vp'(L)=0,     & 
        \end{array}\right.
    \end{align*}
    then $\vp\equiv 0$.
\end{lemma}
\begin{proof}
    By a slight abuse of notation, we extend $\vp$ by zero outside of $[0, L]$, and we keep denoting this extension by the same letter. Hence, $\vp\in H^2(\R)$ and we have, in the sense of distributions,
    \begin{align*}
        -\veps \vp'''+M\vp'-\mu \vp=\veps\big(\vp''(L)\delta_{L}-\vp''(0)\delta_0\big),
    \end{align*}
    where $\delta_{x_0}$ denotes the Dirac measure at $x_0$. Taking Fourier transform, we have the entire function $\hat\vp(\xi)=\int_0^L \vp(x)e^{-ix\xi}dx$, $\xi\in\mathbb{C}$ satisfying
    \begin{align*}
        (i\veps\xi^3+iM\xi-\mu)\hat\vp(\xi)=\veps\big(\vp''(L)e^{-iL\xi}-\vp''(0)\big).
    \end{align*}
    Let us denote $P(\xi):=\xi^3+\tfrac{M}{\veps}\xi+\tfrac{i\mu}{\veps}$, so that the left-hand side above equals $i\veps P(\xi)\hat\vp(\xi)$. We show that necessarily $\vp''(0)=\vp''(L)=0$:
    \begin{itemize}
        \item If $\vp''(L)=0$, then the right-hand side is constant equal to $-\veps\vp''(0)$. It must vanish at any root of $P$, which necessarily implies that $\vp''(0)=0$.
        \item If $\vp''(L)\neq 0$, then every root of $P$, counted with multiplicity, must be a zero of the entire function $\xi\mapsto \vp''(L)e^{-iL\xi}-\vp''(0)$. Due to the exponential structure, these complex zeros are simple and exist only if $\vp''(0)\neq 0$; we call them $\xi_1,\xi_2, \xi_3\in \mathbb{C}$. Note that they all satisfy $\Im\xi_j=\tfrac{1}{L}\ln\big|\tfrac{\vp''(0)}{\vp''(L)}\big|$, so they have the same imaginary part which, due to Vieta's relations $\xi_1+\xi_2+\xi_3=0$, we deduce it is necessarily zero. Then, $\xi_1$, $\xi_2$ and $\xi_3$ are real and  $P$ is a polynomial with real coefficients, since $i\mu/\veps=-\xi_1\xi_2\xi_3$. This is a contradiction since $P'(\xi)=3\xi^2+M/\veps>0$ on $\R$ implies that $P$ has only one real root.
    \end{itemize}
    Therefore $\vp\in H^3(\R)$ and by regularity bootstrap we obtain that $\vp\in C^\infty(\R)$. By ODE uniqueness with $\vp(0)=\vp'(0)=\vp''(0)=0$, we conclude that $\vp\equiv 0$.
\end{proof}

\subsection{Auxiliary cost and blow-up}

Since \eqref{eq:KdV-aux} is not well-posed in $L^2$ for $L^2$-controls, at this level of regularity we define its null controls through its moments. For $y$ a classical solution of \eqref{eq:KdV-aux} and $(i\ld, \vp_\ld)$ an eigenpair of $\A_\veps^{\per}$, integration by parts against $\vp_\ld$ yields
\begin{align}\label{eq:moment}
    e^{i\ld T}\int_0^L y(T, \cdot)\vp_\ld dx-\int_0^L y_0\vp_\ld dx=\veps\vp_\ld'(L)\int_0^T e^{i\ld t}vdt.
\end{align}
Since $\A_\veps^\per$ is skew-adjoint with compact resolvent, its normalized eigenfunctions form an orthonormal basis of $L^2(0, L)$. Therefore, given $y_0\in L^2(0, L)$, we have that $v\in L^2(0, T)$ is a null-control of \eqref{eq:KdV-aux} if and only if, for every eigenpair $(i\ld, \vp_\ld)$ of $\A_\veps^{per}$ it holds
\begin{align}\label{eq:moment-null}
    \veps\vp_\ld'(L)\int_0^T v(t) e^{i\ld t}dt=-\int_0^L y_0\vp_\ld dx.
\end{align}
We denote by $\V(y_0)$ the set of such null-controls $v\in L^2(0, T)$. Note that $\V(y_0)$ is a closed affine subspace of $L^2(0, T)$, so it contains an element of minimal norm as long as it is non-empty. Let us then define
\begin{align*}
    \kC_{\mathrm{aux}}(\veps, T):=\sup_{\norm{y_0}_{L^2}=1}\inf\Big\{\norm{v}_{L^2(0, T)}\ \big|\ v\in \V(y_0)\Big\}.
\end{align*}
Below we show that lower bounds on $\kC_{\aux}$ will translate into lower bounds for $\kC_{\mathrm{cost}}$.

\begin{lemma}\label{lem:cost-aux}
    Let $M>0$ and $T>0$. Then, for every $\veps>0$ it holds
    \begin{align}\label{ineq:cost-lowerbound-aux}
        \kC_{\mathrm{cost}}(\veps, T)\geq \dfrac{1}{2\kC_{\mathrm{aux}}(\veps, T)}\big(\kC_{\mathrm{aux}}(\veps, T)^2-\tfrac{1}{\veps}\big).
    \end{align}
\end{lemma}
\begin{proof}
    Let us assume without loss of generality that $\kC_{\mathrm{cost}}(\veps, T)<+\infty$. For $y_0\in L^2(0, L)$, let us take the minimal-norm null control $u\in L^2(0, T)$ for \eqref{eq:main-KdV}. First, note that $v:=u-y_x(\cdot, 0)\in \V(y_0)$, since for such a control identity \eqref{eq:moment} holds for classical solutions $y$ of \eqref{eq:main-KdV}, and so does by density for solutions in $X_T$ using that $(y_0, u)\mapsto y_x(\cdot, 0)$ is continuous from $L^2(0, L)\times L^2(0, T)$ into $L^2(0, T)$ by \cref{prop:wellposed}. Second, by the reverse triangle inequality and the dissipation identity \eqref{ineq:y-dissip},
    \begin{align*}
        \big|\norm{u}_{L^2(0, T)}-\norm{v}_{L^2(0, T)}\big|^2\leq \norm{u-v}_{L^2(0, T)}^2=\norm{y_x(\cdot, 0)}_{L^2(0, T)}^2=\norm{u}_{L^2(0, T)}^2+\veps^{-1}\norm{y_0}_{L^2(0, L)}^2.
    \end{align*}
    Since $\norm{u}_{L^2(0, T)}\leq \kC_{\mathrm{cost}}\norm{y_0}_{L^2(0, L)}$, we have
    \begin{align*}
        \norm{v}_{L^2(0, T)}\leq \Big(\kC_{\mathrm{cost}}+\sqrt{\kC_{\mathrm{cost}}^2+\tfrac{1}{\veps}}\Big)\norm{y_0}_{L^2(0, L)},
    \end{align*}
    and as long as $\kC_{\aux}\neq 0$, then estimate \eqref{ineq:cost-lowerbound-aux} follows.
\end{proof}

\begin{remark}
    It is not possible to transfer upper bounds from \eqref{eq:KdV-aux} to \eqref{eq:main-KdV}. For every null control $u$ of \eqref{eq:main-KdV}, we have $\norm{y_x(\cdot, 0)}_{L^2(0, T)}\geq \veps^{-1/2}\norm{y_0}_{L^2(0, L)}$ and consequently any bound on $u$ obtained by an auxiliary control $v=u-y_x(\cdot, 0)$ blows up like $\veps^{-1/2}$. Actually, it can be shown that \eqref{eq:KdV-aux} is never uniform null controllable.
\end{remark}

Following the complex-analytic approach of Coron and Guerrero \cite{CG05}, Nguyen established lower bounds on the cost of fast controls for fractional heat and Schrödinger equations \cite{Ngu26:Schr-heat} and for the Korteweg-de Vries equation \cite{Ngu26:KdV}. In the moment method, a null control defines an auxiliary entire function (its Fourier transform on $[0, T]$), which vanishes at all eigenvalues but one due to the moments condition \eqref{eq:moment}. Since the time window limits the growth of this function, it cannot have too many zeros in a given region $D\subset\mathbb{C}$ without being to large. The main idea is that lower bounds follow from the number of eigenvalues lying in $D$. In their context, $D$ is chosen to be the shifted-half plane $\{\Im z>-\gamma\}$, and then a representation formula along with an optimization on the parameter $\gamma$ yields the desired lower bounds. In our case, we choose $D$ to be a disk of radius $R>0$ centered at $\ld_0$, and exploit that the spectrum of $\A_\veps^\per$ looks like that of transport spectrum as $\veps\to 0^+$. These eigenvalues are evenly spaced and many of them lie in $D$ once we assume that $T<L/M$. Unlike the half-plane, the disk does not see the dispersive part of the spectrum where the eigenvalues become sparse and worsen the estimate. The conclusion then follows by Jensen's formula and an optimization on the parameter $R$, whose size is limited by the dispersion.

\begin{proof}[Proof of \cref{thm:mainlower}]
    Since \eqref{eq:main-KdV} is null controllable for fixed $\veps>0$ and $T>0$, we have $\kC_{\mathrm{cost}}(\veps, T)<+\infty$. Therefore, by \cref{lem:cost-aux}, we have $\mc{V}(y_0)\neq \emptyset$ for every $y_0\in L^2(0, L)$.
    For each $k\in \N_{\geq 0}$ pick the zero $\al_k\in I_k$ of $\mc{F}$ given by \cref{lem:spectral}. Then $(\ld_k)_k$, with $\ld_k:=\ld(\al_k)$, is an increasing family of positive numbers, and $\pm i\ld_k$ are the eigenvalues of $\A_\veps^\per$ with eigenvectors $\vp_k:=\vp_{\al_k}$ and $\overline{\vp_k}$, respectively. Let us set $\psi_0:=\vp_0/\norm{\vp_0}_{L^2(0, L)}$. Let us pick $v^R\in \V(\Re\psi_0)$ and $v^I\in \V(\Im\psi_0)$ of minimal norm, set $v:=v^R-iv^I$ and define $V(z):=\int_0^T v(t)e^{izt}dt$. By definition of $v$ and the moments condition for null controls \eqref{eq:moment-null}, for every eigenpair $(i\ld, \vp)$ it holds
    \begin{align*}
        \veps\vp'(L)V(\ld)=-\inn{\vp, \psi_0}.
    \end{align*}
    Observe that $\vp'(L)\neq 0$ for every eigenfunction $\vp$ by \cref{app:lem:UCP}, otherwise $\vp'(0)=\vp'(L)=0$ would imply $\vp\equiv 0$ by unique continuation. 
    Since $\vp_k\perp \vp_j$ for $k\neq j$ and $\vp_k\perp \overline{\vp_j}$ for every $j, k$, we have $V(\ld_k)=0$ for $k\geq 1$, $V(-\ld_k)=0$ for $k\geq 0$ and $|V(\ld_0)|=\veps^{-1}|\psi_0'(L)|^{-1}$.

    Let $n$ be fixed later on. For $1\leq j\leq n$, let us pick $d$, to be fixed later on, such that
    \begin{align}\label{ineq:bound-d}
        \ld(j\pi/L)=\dfrac{2\pi Mj}{L}\left(1+\dfrac{4\pi^2j^2}{ML^2}\veps\right)\leq dj.
    \end{align}
    Since $\al_k<(k+1)\pi/L$, we get $\ld_k<d(k+1)$ for $0\leq k\leq n-1$. Note that $0<\ld_k-\ld_0<d(k+1)$ for $1\leq k\leq n-1$ and $\ld_k+\ld_0<d(k+2)\leq d(n+1)$ for $0\leq k\leq n-1$. This means that the $2n-1$ distinct zeros $\ld_1,\ldots, \ld_{n-1}$ and $-\ld_0,\ldots, -\ld_{n-1}$ of $z\mapsto V(z)$ lie within the open disk of radius $R:=d(n+1)$ centered at $\ld_0$. If we set $N:=n+1$, by employing \cref{app:lem:counting} with $\ell=\ld_0$ we get
    \begin{align*}
        \sum_{j=2}^{N-1} \ln\left(\frac{N}{j}\right)+\sum_{j=2}^{N} \ln\big(\frac{N}{j}\big)\leq \ln\big(\sqrt{T}\norm{v}_{L^2}\veps|\psi_0'(L)|\big)+\dfrac{TdN}{\pi}.
    \end{align*}
    Note that
    \begin{align*}
        \sum_{j=2}^{N-1} \ln\left(\frac{N}{j}\right)+\sum_{j=2}^{N} \ln\left(\frac{N}{j}\right)=2(N\ln N-\ln N!-\ln N)\geq 2N-3\ln N-2,
    \end{align*}
    where we used that $N!\leq e\sqrt{N}(N/e)^N$, so that $\ln N!\leq 1-N+\big(\tfrac{1}{2}+N\big)\ln N$. Hence,
    \begin{align}\label{ineq:ln-v}
        \ln\big(\sqrt{T}\norm{v}_{L^2}\veps|\psi_0'(L)|\big)\geq \left(2-\dfrac{Td}{\pi}\right)N-3\ln N-2.
    \end{align}

    \paragraph{\textit{Parameter's choice.}} By scaling in \eqref{ineq:bound-d}, let $n_*:=\tfrac{L}{2\pi}\sqrt{\tfrac{M}{\veps}\vt}$ where $\vt$ is a parameter to be chosen, and set $n=\lfloor n_*\rfloor$, so that $N=n+1$ satisfies $n_*<N\leq n_*+1$. This way, $4\pi^2 n^2\veps\leq \vt ML^2$ and therefore \eqref{ineq:bound-d} holds with $d=2\pi M(1+\vt)/L$, which is independent of $N$ and $\veps$. Let us parametrize $T=\tau L/M$, where $\tau<1$, and we want to pick $\vt$ so that
    \begin{align*}
        \left(2-\dfrac{Td}{\pi}\right)n_*=\dfrac{\kappa}{\sqrt{\veps}} \dfrac{(L-TM)^{3/2}}{T^{1/2}},
    \end{align*}
    where $\kappa>0$ is a parameter to be adjusted. If we introduce the chosen parameters in the identity above we get $(\tau\vt)^{1/2}(1-\tau-\tau\vt)=\kappa\pi(1-\tau)^{3/2}$, which lead us to set $\tau\vt=r(1-\tau)$ for $r>0$ and so $r^{1/2}(1-r)=\pi\kappa$. Since $r\mapsto r^{1/2}(1-r)$ attains its maximum at $r=1/3$, we have $\kappa=\tfrac{2}{3\pi\sqrt{3}}$ (meaning that $\vt=\tfrac{1}{3}\tfrac{(1-\tau)}{\tau}$), and 
    \begin{align*}
        \left(2-\dfrac{Td}{\pi}\right)n_*=\dfrac{1}{\sqrt{\veps}}\dfrac{2}{3\pi\sqrt{3}} \dfrac{(L-TM)^{3/2}}{T^{1/2}}=:\dfrac{\gamma_T}{\sqrt{\veps}}.
    \end{align*}
    Since $n_*<N\leq n_*+1\leq 2n_*$ for $n_*\geq 1$, we have $\big(2-\tfrac{Td}{\pi}\big)N\geq \big(2-\tfrac{Td}{\pi}\big)n_*$ and $-3\ln N-2\geq \ln [e^{-2}(2n_*)^{-3}]$, and from the previous bound \eqref{ineq:ln-v}, we have
    \begin{align*}
        \ln \big(\sqrt{T}\norm{v}_{L^2(0, T)}\veps |\psi_0'(L)|\big)\geq \dfrac{\gamma_T}{\sqrt{\veps}}+\ln [e^{-2}(2n_*)^{-3}].
    \end{align*}
    By \cref{lem:eigen-bound}, there exists $\veps_0>0$ such that $\veps|\psi_0'(L)|\leq 2\sqrt{\veps M/L}$ for $\veps\in (0, \veps_0)$. With this at hand, since $(2n_*)^{-3}=\pi^3\veps^{3/2}L^{-3}(\vt M)^{-3/2}$, we get
    \begin{align*}
        \norm{v}_{L^2(0, L)}\geq \dfrac{e^{-2}}{2}\sqrt{\dfrac{L}{\veps MT}}\pi^3 \veps^{3/2} L^{-3}(\vt M)^{-3/2}e^{\gamma_T/\sqrt{\veps}}=c\veps e^{\gamma_T/\sqrt{\veps}},
    \end{align*}
    with $c=c(T, M, L)>0$. Since $v^R$ and $v^I$ are real-valued null controls of minimal norm, we have $\norm{v^R}_{L^2(0, T)}\leq \kC_{\aux}\norm{\Re\psi_0}_{L^2(0, L)}$ and $\norm{v^I}_{L^2(0, T)}\leq \kC_{\aux}\norm{\Im\psi_0}_{L^2(0, L)}$, with $\norm{\Re\psi_0}_{L^2(0, L)}^2+\norm{\Im\psi_0}_{L^2(0, L)}^2=1$. Therefore, since $v=v^R-iv^I$,
    \begin{align*}
        \kC_{\aux}(\veps, T)\geq \sqrt{\norm{v^R}_{L^2(0, T)}^2+\norm{v^I}_{L^2(0, T)}^2}=\norm{v}_{L^2(0, T)}\geq ce^{\gamma_T/\sqrt{\veps}}.
    \end{align*}
    Since $s\mapsto (s^2-1/\veps)/(2s)$ is increasing and $\tfrac{s^2-1/\veps}{2s}\geq \tfrac{s}{4}$ when $s\geq \sqrt{2/\veps}$, up to shrinking $\veps_0>0$ so that $c\veps e^{\gamma_T/\sqrt{\veps}}\geq \sqrt{2/\veps}$ for $\veps\in (0, \veps_0)$, using \cref{lem:cost-aux} we finally obtain
    \begin{align*}
        \kC_{\mathrm{cost}}(\veps, T)\geq \dfrac{1}{2\kC_{\mathrm{aux}}(\veps, T)}\big(\kC_{\mathrm{aux}}(\veps, T)^2-\tfrac{1}{\veps}\big)\geq \dfrac{c}{4}\veps e^{\gamma_T/\sqrt{\veps}}.
    \end{align*}
\end{proof}

\section{Concluding remarks}\label{s:remarks}

\subsection{On the transport sign} From Rosier's work \cite[Theorem 1.2]{Ros97}, it is known that the classical linear KdV equation, that is, \eqref{eq:main-KdV} with $\veps=1$ and $M=-1$, with initial data $y_0\in L^2(0, L)$ and Neumann control $u\in L^2(0, T)$, is not exactly controllable if and only if $L$ belongs to the set of critical lengths
\begin{align*}
    \mc{N}=\left\{2\pi\sqrt{\frac{k^2+k\ell+\ell^2}{3}}\ \Big| \ k,\ell\in \N^*\right\}.
\end{align*}
As previously mentioned, for the system \eqref{eq:main-KdV} considered here, exact controllability can be established by the HUM method, following the classical compactness-uniqueness method for observability and the unique continuation of eigenfunctions \cref{app:lem:UCP} for $M>0$. In particular, we do not encountner the critical length phenomena here.

It is worth mention that uniform null controllability cannot be expected for \eqref{eq:main-KdV} if we were to assume that $M<0$. By scaling $x=\sqrt{\tfrac{\veps}{|M|}}\bx$ and $t=\tfrac{\sqrt{\veps}}{|M|^{3/2}}\bt$, we obtain
\begin{align}\label{eq:KdV-rescaeled}
\left\{
\begin{array}{rl}
y_\bt+y_{\bx\bx\bx}+y_{\bx} = 0, & (\bt,\bx)\in (0, \mathbf{T})\times (0, \mathbf{L}),\\
y(\bt, 0)=y(\bt, \mathbf{L})=0, & \bt\in (0, \mathbf{T}),\\
y_{\bx}(\bt, \mathbf{L}) = \bu(\bt), & \bt\in (0, \mathbf{T}),\\
y(0, \bx) =  y_0(\bx), & \bx\in (0, \mathbf{L}),
\end{array}
\right.
\end{align}
where $\bL:=L\sqrt{|M|/\veps}$, $\mathbf{T}:=|M|^{3/2}T/\sqrt{\veps}$ and $\bu(\bt):=\sqrt{\veps/|M|}u(t)$. Note that the dependence of $\mathbf{T}$ on $\veps$ is harmless for the following argument, since the critical length obstruction holds at every time and $\sigma_\veps(T)=\norm{S^{rscl}(\mathbf{T})}$, where $S^{rscl}$ denotes the semigroup of the rescaled system, that is, \eqref{eq:KdV-rescaeled} with $\bu=0$.
If $\bL\in \mc{N}$, by \cite[Lemma 3.5]{Ros97}, there exists $\vp\in \mathbb{C}$ and $\vp\neq 0$ satisfying $\vp'''+\vp'+\ld\vp=0$ and $\vp(0)=\vp(\bL)=\vp'(0)=\vp'(\bL)=0$. In particular, $\vp\in \D(\A_\veps^*)$ and $\A_\veps^*\vp=-\ld\vp$. Moreover, since $\vp'(\bL)=0$ and $\Re\inn{\A_\veps^*\vp, \vp}_{L^2(0, L)}=0$, we necessarily have $\Re\ld=0$ and thus $\norm{S^{rscl}(\mathbf{T})\vp}_{L^2(0, L)}=\norm{e^{-\ld \mathbf{T}}\vp}_{L^2(0, L)}=\norm{\vp}_{L^2(0, L)}$. This implies that $\sigma_\veps(T)=1$ for every $T>0$, whenever $\veps\in \{|M|L^2/\ell^2\ |\ \ell\in \mc{N}\}$, that is, a sequence that accumulates at $0$. By \cref{prop:cost-formula}, we get $\kC_{\mathrm{cost}}(\veps, T)=+\infty$ for such family of $\veps$ and every $T>0$, and thus $T_{\mathrm{unif}}=+\infty$ when $M<0$.

\subsection{On the Dirichlet control problem}\label{ss:dirichlet}
In \cite{GG08:exact-uniform-null-KdV, GG09:diff-disp-KdV} uniform null controllability results are obtained for the KdV with a Dirichlet control at $x=0$,
\begin{align*}
\left\{
\begin{array}{rl}
y_t+\veps y_{xxx}-My_x = 0, & (t,x)\in Q_T,\\
y(t, 0)=u(t),~y(t, L)=y_x(t, L)=0, & t\in (0, T),\\
y(0, x) =  y_0(x), & x\in (0, L).
\end{array}
\right.
\end{align*}
For smooth data, one has the identity
\begin{align*}
        \norm{y(T, \cdot)}_{L^2(0, L)}^2+\veps\int_0^T |y_x(t, 0)|^2dt+M\int_0^T|u(t)|^2dt=\norm{y_0}_{L^2(0, L)}^2+2\veps\int_0^T u(t)y_{xx}(t, 0)dt,
\end{align*}
so the control $u=u(t)$ is paired with $y_{xx}(\cdot, 0)$ which is not the trace dissipated by the semigroup. Therefore, our strategy does not seem to be suited to the Dirichlet case, as there is no conservative structure to be exploited. Let us recall that, formally, in the transport limit we have $y_t-My_x=0$ with $y(\cdot, L)=0$ and thus the trace at $x=0$ is the outflow boundary. 
In the dual framework, the observed quantity is $\Phi_{xx}(\cdot, 0)$ with $\Phi=S_\veps^*(\cdot)\Phi_0$, which lies at the inflow boundary of the adjoint dynamics. Therefore, observability is dominated by the exponential decay of the semigroup $S_\veps^*(T)$ and how weak this observation is, which can be measured, for instance, by the exponential weight of a Carleman estimate.
In summary, for the perturbed equation, a Dirichlet control located at $x=0$ has little chance to influence the dynamics in the limit, and the minimal time for uniform controllability might be larger than $L/M$.
In this spirit, a similar lack of energy balance between the control and the dissipated trace in the one dimensional transport-diffusion case is what prevents this strategy to be exploited in that, and many other interesting cases.

\appendix

\section{}\label{appendix}

\subsection{Analysis lemmata} We first give a statement of the classical Douglas lemma \cite{Dou66} that serves the purpose of this manuscript.

\begin{lemma}\label{lem:douglas}
    Let $\X, \U, \mc{Z}$ be Hilbert spaces, $F\in \L(\X, \mc{Z})$, $G\in \L(\U, \mc{Z})$ and $K\geq 0$. The following assertions are equivalent:
    \begin{enumerate}
        \item For every $x\in \X$ there is $u\in \U$ with $Gu=Fx$ and $\norm{u}_{\U}\leq K\norm{x}_{\X}$.
        \item $\norm{F^*z}_{\mc{X}}\leq K\norm{G^* z}_{\U}$ for every $z\in \mc{Z}$.
    \end{enumerate}
\end{lemma}
\begin{proof}
    For the first implication, let $z\in \mc{Z}$ and $x\in \X$, and pick $u$ as in $(1)$. Then,
    \begin{align*}
        |\inn{F^* z, x}_{\X}|=|\inn{z, Gu}_{\mc{Z}}|=|\inn{G^* z, u}_{\U}|\leq K\norm{G^* z}_{\mc{U}}\norm{x}_{\X},
    \end{align*}
    and taking the supremum over $\norm{x}_{\X}\leq 1$ yields $(2)$.

    For the second implication, assume that $(2)$ holds. For every $x\in \X$ let us set $\ell_x(y):=\inn{z, Fx}_{\mc{Z}}$ where $y=G^*z$. To see that it is well-defined on $\mathrm{ran}(G^*)$, by linearity, if $G^*z=0$ then $F^*z=0$ and so $\ell_x(G^*z)=\inn{z, Fx}_{\mc{Z}}=\inn{F^*z, x}_{\X}=0$. Moreover,
    \begin{align*}
        |\ell_x(G^*z)|\leq \norm{F^*z}_{\X}\norm{x}_{\X}\leq K\norm{G^*z}_{\U}\norm{x}_{\X}.
    \end{align*}
    Then by density we can extend $\ell_x$ to $\overline{\mathrm{ran}(G^*)}$ and apply the Riesz-representation theorem to find $u\in \overline{\mathrm{ran}(G^*)}\subset \U$ such that $\ell_x(y)=\inn{y, u}_{\U}$ and $\norm{u}_{\U}=\norm{\ell_x}\leq K\norm{x}_{\X}$. In particular, $\inn{G^*z, u}_{\U}=\inn{z, Fx}_{\mc{Z}}$ for every $z\in \mc{Z}$, that is, $\inn{z, Gu}_{\mc{Z}}=\inn{z, Fx}_{\mc{Z}}$, from which follows that $Gu=Fx$.
\end{proof}

Below we provide a version of a weighted Poincaré inequality.

\begin{lemma}\label{lem:poincare-weighted}
    For every $\Phi\in H_0^1(0, L)$ and $\kappa\in \R$ it holds
    \begin{align*}
        \int_0^L e^{\kappa x}|\Phi|^2dx\leq \Big(\frac{\kappa^2}{4}+\frac{\pi^2}{L^2}\Big)^{-1}\int_0^L e^{\kappa x}|\Phi'|^2dx.
    \end{align*}
\end{lemma}
\begin{proof}
    Let us pick $\Psi:=e^{\kappa x/2}\Phi\in H_0^1(0, L)$. Hence $e^{\kappa x/2}\Phi'=\Psi'-\tfrac{\kappa}{2}\Psi$ and
    \begin{align*}
        \int_0^L e^{\kappa x}|\Phi'|^2dx&=\int_0^L \Big|\Psi'-\frac{\kappa}{2}\Psi\Big|^2dx\\
        &=\int_0^L |\Psi'|^2dx+\frac{\kappa^2}{4}\int_0^L |\Psi|^2dx-\frac{\kappa}{2}|\Psi|^2\Big|_0^L\\
        &\geq \Big(\frac{\pi^2}{L^2}+\frac{\kappa^2}{4}\Big)\int_0^L |\Psi|^2dx=\Big(\frac{\pi^2}{L^2}+\frac{\kappa^2}{4}\Big)\int_0^L e^{\kappa x}|\Phi|^2dx,
    \end{align*}
    where we used the optimal one-dimensional Poincaré inequality.
\end{proof}

\subsection{A complex analysis lemma} The following lemma counts the zeros of an auxiliary analytic function inside a disk.

\begin{lemma}\label{app:lem:counting}
    Let $v\in L^2(0, T; \mathbb{C})$ and set $V(z):=\int_0^T v(t)e^{izt}dt$. Pick $\ell\in \R$ such that $V(\ell)\neq 0$ and let $\zeta_1,\ldots, \zeta_m$ be distinct zeros of $V$ with $|\zeta_j-\ell|<R$. Then
    \begin{align*}
        \sum_{j=1}^m \ln\dfrac{R}{|\zeta_j-\ell|}\leq \ln\dfrac{\sqrt{T}\norm{v}_{L^2(0, T)}}{|V(\ell)|}+\dfrac{TR}{\pi}.
    \end{align*}
\end{lemma}
\begin{proof}
    Since $z\mapsto V(z)$ is entire, by Jensen's formula \cite[Chapter 5, Section 3.1]{Ahl79} we have
    \begin{align*}
        \ln|V(\ell)|=-\sum_{|\zeta-\ell|<R} \ln\dfrac{R}{|\zeta-\ell|}+\dfrac{1}{2\pi}\int_0^{2\pi} \ln|V(\ell+Re^{i\theta})|d\theta,
    \end{align*}
    where the sum runs over all zeroes $\zeta$ of $V$ in the open disc of radius $R$, counted with multiplicity.
    By Cauchy-Schwarz,
    \begin{align*}
        |V(\ell+z)|\leq \int_0^T |v(t)| e^{-t\Im z} dt\leq \sqrt{T}\norm{v}_{L^2(0, T)} e^{T(\Im z)_-},
    \end{align*}
    where $(\Im z)_-:=\max(0, -\Im z)$. Therefore, since $\Im(Re^{i\theta})=R\sin\theta$,
    \begin{align*}
        \ln|V(\ell)|&\leq -\sum_{j=1}^m \ln\dfrac{R}{|\zeta_j-\ell|}+\dfrac{1}{2\pi}\int_0^{2\pi}\ln \sqrt{T}\norm{v}_{L^2(0, T)}d\theta+\dfrac{TR}{2\pi}\int_0^{2\pi}(\sin\theta)_- d\theta\\
        &\leq -\sum_{j=1}^m \ln\dfrac{R}{|\zeta_j-\ell|}+\ln \sqrt{T}\norm{v}_{L^2(0, T)}+\dfrac{TR}{\pi}.        
    \end{align*}
    Rearranging the last estimate yields the result.
\end{proof}

\bibliographystyle{alpha}
\bibliography{bibliography.bib}

\end{document}